\documentclass[11pt,a4paper]{article}
\usepackage[utf8]{inputenc}\usepackage[T1]{fontenc}
\usepackage{lmodern}
\usepackage[margin=2.5cm]{geometry}
\usepackage{amsmath,mathtools,amssymb,amsthm,enumitem,tikz,booktabs}
\usepackage{float}\usepackage{caption} 
\usetikzlibrary{arrows.meta,calc}
\usepackage[colorlinks=true,linkcolor=blue,urlcolor=blue,citecolor=blue,hypertexnames=false]{hyperref}
\newtheorem{maintheorem}{Theorem}
\newtheorem{theorem}{Theorem}[section]\newtheorem{proposition}[theorem]{Proposition}
\newtheorem{lemma}[theorem]{Lemma}\newtheorem{corollary}[theorem]{Corollary}
\theoremstyle{remark}\newtheorem{remark}[theorem]{Remark}

\newcommand{\C}{\mathbb C}\newcommand{\R}{\mathbb R}\newcommand{\PP}{\mathbb P}
\newcommand{\SU}{\mathrm{SU}}\newcommand{\SO}{\mathrm{SO}}\newcommand{\SL}{\mathrm{SL}}
\newcommand{\PGL}{\mathrm{PGL}}\newcommand{\Sym}{\mathrm{Sym}}

\title{From quadrics to determinants:\\ Milnor fibres, symmetric spaces and orbit geometry}
\author{Jos\'e Seade\quad and\quad Alberto Verjovsky\\[4pt]
\small Instituto de Matem\'aticas, UNAM, Unidad Cuernavaca}
\date{\small In memory of L\^e D\~ung Tr\'ang (1947--2025)}
\begin{document}\maketitle

\begin{abstract}
An equivariant proof of the Arnold--Kuiper--Massey theorem, found in joint work
with L\^e D\~ung Tr\'ang, brings together the Milnor fibre of a quadric,
its monodromy and the interval of orthogonal orbits in projective space.
We extend this picture to symmetric and general determinants, Pfaffians and
the exceptional cubic norm. The global Milnor fibre is equivariantly
diffeomorphic to the tangent bundle of a compact symmetric space, with
monodromy the differential of a free cyclic action; the projective complement
is therefore the tangent bundle of the quotient. The projective orbit space
is a simplex. On the wonderful compactification it becomes a cube whose
coordinates retain the ratios of spectral values lost under degeneration.
We construct these coordinates and give explicit equivariant reconstructions
in the classical families. For the four cubic norms associated with the
Severi varieties, the cube is a square: Cremona exchanges its two boundary
sides, and the exceptional side recovers the original quadric picture in
$\PP^{d+1}$, $d=1,2,4,8$. Together with the quadric itself, these cases give an
orbit cube for every irreducible Hermitian symmetric space of tube type and rank
at least two.
Each compactification carries a $K$-equivariant real structure whose restriction
to the projective complement is the fibrewise antipodal map. Its quotient is a manifold only for the conic, where it is the four-sphere of
Arnold, Kuiper and Massey.
\end{abstract}

\noindent\textbf{Mathematics Subject Classification (2020).} Primary 32S55, 14M27, 57S15; Secondary 14E07, 17C40, 32M15, 53C35.

\noindent\textbf{Keywords.} Milnor fibre, monodromy, determinantal hypersurfaces, wonderful compactification, complete quadrics, Severi varieties, Jordan algebras, Arnold--Kuiper--Massey theorem.

\medskip
\noindent\emph{In memoriam.}
L\^e D\~ung Tr\'ang was a very dear friend of Mexico. He visited our country regularly
from the early 1980s until shortly before his death, taught courses on various aspects
of singularity theory, and worked with several of us. In 2007 we held a conference in
his honour to celebrate his sixtieth birthday. The Milnor fibre and its monodromy were central to L\^e's work. With
C.~P.~Ramanujam he proved that, for families of isolated hypersurface singularities of
complex dimension different from two, constancy of the Milnor number implies constancy of
the topological type \cite{LeRam}. His work on the carrousel led to his theorem on the
existence of a fixed-point-free geometric monodromy \cite{Le75}. We use throughout the
relation between the homogeneous Milnor fibre and the projective complement studied by L\^e
and Ch\'eniot \cite{Le-Cheniot}. Our paper with L\^e \cite{LSV} grew out of one of his
visits to Mexico, and the present work returns to the description of quadrics that we
studied together.

\section{Introduction}
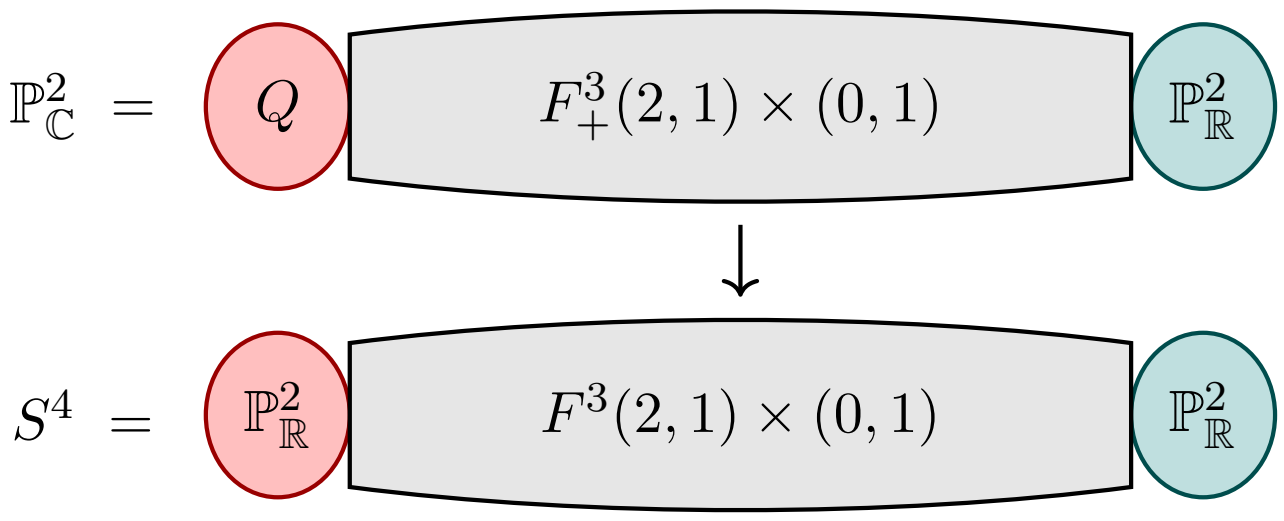
\begin{figure}[H]\centering
\begin{tikzpicture}[scale=0.68]
\node at (-1.9,0) {$\PP^2_\C\;=$};
\fill[red!25,draw=red!60!black,thick] (0,0) ellipse (0.7 and .8);
\fill[teal!25,draw=teal!60!black,thick] (9,0) ellipse (0.7 and .8);
\fill[black!10,draw=black,thick] (0.7,0.7) .. controls (3,1.0) and (6,1.0) .. (8.3,0.7) -- (8.3,-0.7) .. controls (6,-1.0) and (3,-1.0) .. (0.7,-0.7) -- cycle;
\node at (0,0) { $Q$};
\node at (9,0) { $\PP^2_\R$};
\node at (4.5,0) { $F_+^3(2,1)\times(0,1)$};
\draw[->,thick] (4.5,-1.15)--(4.5,-1.85);
\begin{scope}[yshift=-3cm]
\node at (-1.9,0) {$S^4\;=$};
\fill[red!25,draw=red!60!black,thick] (0,0) ellipse (0.7 and .8);
\fill[teal!25,draw=teal!60!black,thick] (9,0) ellipse (0.7 and .8);
\fill[black!10,draw=black,thick] (0.7,0.7) .. controls (3,1.0) and (6,1.0) .. (8.3,0.7) -- (8.3,-0.7) .. controls (6,-1.0) and (3,-1.0) .. (0.7,-0.7) -- cycle;
\node at (0,0) { $\PP^2_\R$};
\node at (9,0) { $\PP^2_\R$};
\node at (4.5,0) { $F^3(2,1)\times(0,1)$};
\end{scope}
\end{tikzpicture}
\caption{The Arnold--Kuiper--Massey theorem in the picture of \cite{LSV}. Both spaces
are double mapping cylinders over an interval of $\SO(3)$-orbits. Complex conjugation
fixes $\PP^2_\R$, folds the conic $Q\cong S^2$ onto $\PP^2_\R$ by the antipodal map,
and forgets the orientation of the planes in the principal orbits.}\label{fig:akm}
\end{figure}

The theorem of Arnold, Kuiper and Massey identifies the quotient of $\PP^2_\C$ by
complex conjugation with the four-sphere. In joint work with L\^e D\~ung
Tr\'ang \cite{LSV} we placed it in an equivariant setting, and two facts about a
smooth quadric $Q\subset\PP^n_\C$ lie at its core. First, the Milnor fibre of the
quadratic form is the tangent bundle $TS^n$, and its monodromy is the
differential of the antipodal map; hence
\[
F\cong TS^n,\qquad \PP^n_\C\setminus Q\cong T\PP^n_\R .
\]
Second, for $n\ge2$ the special orthogonal group organises $\PP^n_\C$ into a one-parameter family of
orbits, an interval with $Q$ at one end and the zero section $\PP^n_\R$ at the
other. On $\PP^2_\C$, complex conjugation preserves this picture, and the quotient
has the orbit data of the orthogonal action on $S^4$ (Figure~\ref{fig:akm}).

This article shows that both facts are the simplest case of a phenomenon for
determinantal hypersurfaces. In all these cases \emph{the Milnor
fibre is the tangent bundle of a compact symmetric space, and its monodromy is
the differential of a free action on the zero section}. The orbit interval
becomes a simplex, and on the wonderful compactifications a cube. In the cubic
series of Severi varieties the original quadric picture reappears, in dimensions
$2,3,5,9$, as one side of an orbit square.

\subsection*{The simplest case, in one picture}
\begin{figure}[H]\centering
\begin{tikzpicture}[scale=0.78,>=Stealth]
\begin{scope}[shift={(-1.282,0)}]
\draw[thick] (0,1.3)--(3,1.3);
\fill (0,1.3) circle (2pt); \fill (3,1.3) circle (2pt);
\node[above,font=\small] at (0,1.4) {$Q$};
\node[above,font=\small] at (3,1.4) {$\PP^2_\R$};
\node[below,font=\scriptsize,align=center] at (0,1.15) {coincident\\ pairs};
\node[below,font=\scriptsize,align=center] at (3,1.15) {antipodal\\ pairs};
\node[font=\small] at (1.5,-1.0) {$\PP^2/\SU(2)$};
\end{scope}
\begin{scope}[xshift=6.2cm]
\coordinate (A) at (0,0); \coordinate (B) at (3.4,0); \coordinate (C) at (1.7,2.8);
\draw[thick] (A)--(B)--(C)--cycle;
\draw[very thick,blue] (A)--(B);
\foreach \p in {A,B,C} \fill (\p) circle (2pt);
\node[left,font=\small] at (A) {$A$};
\node[above,font=\small] at (C) {$C$};
\node[below,font=\scriptsize,blue] at (1.7,-0.05) {$\det S=0$};
\node[left,font=\scriptsize,align=right] at (-0.45,0.4) {double\\ lines};
\node[font=\small] at (1.7,-1.0) {$\PP^5/\SU(3)$};
\end{scope}
\begin{scope}[xshift=12.6cm,shift={(1.282,0)}]
\draw[thick] (0,2.8)--(2.8,2.8)--(2.8,0);
\draw[very thick,blue] (0,0)--(2.8,0);
\draw[very thick,red] (0,0)--(0,2.8);
\foreach \p in {(0,0),(2.8,0),(0,2.8),(2.8,2.8)} \fill \p circle (2pt);
\node[above right,font=\small] at (2.8,2.8) {$C$};
\node[left,font=\small,red] at (0,0) {$Q$};
\node[left,font=\small,red] at (0,2.8) {$\PP^2_\R$};
\node[left,font=\scriptsize,red,align=right] at (-0.05,1.4) {double line,\\ two points};
\node[below,font=\scriptsize,blue] at (1.4,-0.05) {strict transform};
\node[font=\small] at (1.4,-1.0) {complete conics$/\SU(3)$};
\end{scope}
\end{tikzpicture}
\caption{From the quadric picture to complete conics. Left: binary quadratic forms,
an interval of $\SU(2)$-orbits from the conic $Q$ to $\PP^2_\R$. Middle: conics, a
triangle of $\SU(3)$-orbits; $C$ is the zero section of the tangent-bundle model
of the projective complement. Right:
blowing up the Veronese surface opens the vertex $A$ into the red side, which is a
copy of the interval on the left: the orbits of the two marked points in the fibre over a
fixed double line.}\label{fig:story}
\end{figure}
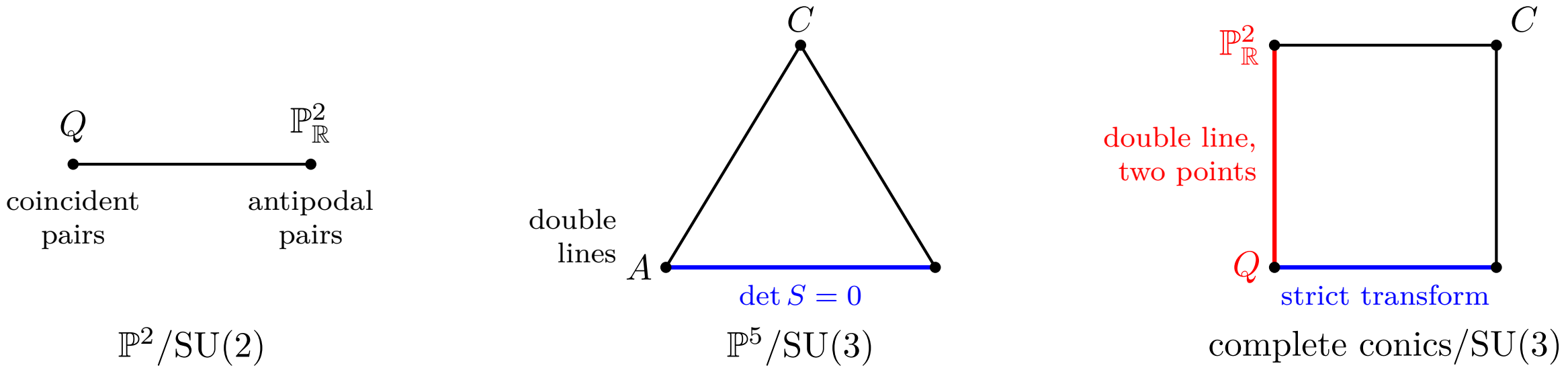

Figure~\ref{fig:story} shows the case of plane conics. We
begin one size smaller, with binary quadratic forms: up to scale, symmetric $2\times2$ matrices
form a $\PP^2$, and the discriminant is the conic $Q=\{ac-b^2=0\}$. This is the quadric picture of
\cite{LSV}: the orbits of $\SU(2)$, acting through $\SO(3)$, form an interval from
$Q$ to $\PP^2_\R$. A binary form is a pair of points on $\PP^1=S^2$, and the orbit
parameter is simply the spherical distance between them: distance $0$ is the
conic of coincident pairs, distance $\pi$ is the $\PP^2_\R$ of antipodal pairs.

Conics in $\PP^2$ are symmetric $3\times3$ matrices up to scale; they form a
$\PP^5$, on which $\SU(3)$ acts by $S\mapsto gSg^t$. Its orbits are classified by the three singular
values of $S$ up to scale, and form a triangle. Its bottom edge is the cubic
$\{\det S=0\}$ of singular conics; its vertex $A$ is the Veronese surface of double
lines; its vertex $C$ is the compact orbit of the conic $x^2+y^2+z^2=0$, which is the
projective image of the zero section of
$\{\det S=1\}\cong T(\SU(3)/\SO(3))$. Now blow up
the Veronese surface, that is, pass to complete conics. The vertex $A$ opens into a
side, and the triangle becomes a square. A point on this new side is a double line
with two marked points on it, and the isotropy group of the line moves these points
as $\SU(2)$ moves pairs of points on a sphere. So the new side is exactly the
interval we started from. Theorem~\ref{thm:C-intro} shows that this happens four
times, for $\R,\C,\mathbb H,\mathbb O$, with the quadric picture in dimensions
$2,3,5,9$.

\subsection*{Milnor fibres as tangent bundles}
Let $f:V\to\C$ be a nonzero homogeneous polynomial of degree $d>0$, $F=f^{-1}(1)$, $D=\PP(f^{-1}(0))$
and $X=\PP(V)\setminus D$. Homogeneity gives a fibration
$V\setminus f^{-1}(0)\to\C^*$ with fibre $F$ and monodromy
$h(v)=e^{2\pi i/d}v$, and $X=F/\langle h\rangle$.

\begin{maintheorem}[Milnor fibres, monodromy and orbit simplices]\label{thm:tangent-simplex}
Consider the homogeneous polynomials
\[
\begin{array}{c|c|c|c}
 V & f & K & M\\ \hline
 \Sym^2\C^m & \det & \SU(m) & \SU(m)/\SO(m)\\
 M_m(\C) & \det & \SU(m)\times\SU(m) & \SU(m)\\
 \Lambda^2\C^{2m} & \operatorname{Pf} & \SU(2m) & \SU(2m)/\mathrm{Sp}(m)\\
 J_{\C} & N & E_6 & E_6/F_4
\end{array}
\]
with $m\ge2$ and $J_\C$ the complex Albert algebra (Section~\ref{sec:background}), of rank $r=m$ in the
classical families and $r=3$ in the exceptional one.
\begin{enumerate}[label=\textup{(\roman*)}]
\item The global Milnor fibre $F$ is $K$-equivariantly diffeomorphic to $TM$,
with $M$ a compact orbit in $F$, and the monodromy corresponds to the
differential of a free action of $\mu_d$ on $M$. Hence
$X\cong T(M/\mu_d)$. Every sufficiently small compact local Milnor fibre at
the origin is equivariantly diffeomorphic to the disc bundle $D(TM)$, with the
same monodromy.
\item The orbit space $\PP(V)/K$ is the simplex
$\Delta_{r-1}=\{s_1\ge\cdots\ge s_r\ge0,\ \sum s_j=1\}$ of normalised spectral
values; $D/K$ is the facet $s_r=0$, the other walls are collisions of spectral
values, and the vertex $s_1=\cdots=s_r$ represents the zero section $M/\mu_d$.
\end{enumerate}
\end{maintheorem}

Here the \emph{spectral values} of an element are its singular values in the
three matrix families (for skew matrices, each counted once), and in the exceptional
case the coefficients of its spectral decomposition in the Albert algebra; all of
this is recalled in Section~\ref{sec:background}. The diffeomorphisms are of smooth
real manifolds; they are not holomorphic.
Mostow's decomposition \cite{MostowFib,Mostow} identifies a complex homogeneous
space with the tangent bundle of its compact form; what is needed here is to
identify the Milnor fibre with such a space and, above all, to control the
monodromy. Damon identifies the classical determinantal Milnor fibres as homogeneous
spaces and determines their compact homotopy models and cohomological monodromy
\cite[Thm.~3.1]{Damon16}; see also Damon--Pike \cite{DP14} for the broader
study of nonisolated matrix singularities. Here the emphasis is on the
equivariant tangent-bundle models, their compatibility with monodromy and their
relation to the projective compactifications.
For the quadric ($m=2$ in the first row) it is the theorem of \cite{LSV} above.
Corollary~\ref{cor:Le} records the consequence for the monodromy in the spirit of
L\^e's theorem \cite{Le75}: it is an equivariant diffeomorphism without fixed points that
preserves a compact core, and in every case of Theorem~\ref{thm:tangent-simplex} other than the conic all its
Lefschetz numbers vanish.

\subsection*{Orbit cubes}
The simplex of Theorem~\ref{thm:tangent-simplex} does not record the ratio of
spectral values that vanish simultaneously. The symmetric
matrices $S_\varepsilon=\operatorname{diag}(1,\varepsilon,t\varepsilon)$,
$0<t\le1$, all converge as $\varepsilon\to0$ to the rank-one matrix
$\operatorname{diag}(1,0,0)$, a vertex of the simplex, and the ratio $t$ of the two
spectral values that vanish in the limit is lost. Classical enumerative geometry has
a remedy that goes back to Chasles and Schubert: replace a quadric $[S]$ by the tuple
of its \emph{compound matrices} $\Lambda^kS$, the matrices of $k\times k$ minors.
The first is $S$ itself, the last is the dual quadric $[S^{-1}]$, and the others
describe the quadrics of tangent planes of each dimension. The closure $X_m$ of the
set of such tuples is the space of \emph{complete quadrics}. For conics a point of
$X_3$ is a conic together with its dual conic; when the conic degenerates to a
double line, the limit remembers a pair of points on that line, and for $S_\varepsilon$
these points are determined by $t$. The analogous closure $Y_m$ for invertible
matrices is the space of \emph{complete collineations}, and the closure $S_m$ of the
tuples of Pfaffian powers $\omega^k$ of nondegenerate skew forms is the space of
\emph{complete skew forms}. All three are \emph{wonderful
compactifications} in the sense of De Concini and Procesi: smooth equivariant
compactifications whose boundary consists of $m-1$ smooth divisors crossing
normally \cite{DCP,Vainsencher,Thaddeus,EH}; Section~\ref{sec:background} gives the
details. For a complete quadric or collineation $x=(T_1,\dots,T_{m-1})$ set $\varphi_k(x)=\sigma_2(T_k)/\sigma_1(T_k)$,
the ratio of the two largest singular values of $T_k$. On nonsingular quadrics it
equals the ratio $\sigma_{k+1}/\sigma_k$ of consecutive spectral values, and
$\varphi(S_\varepsilon)=(\varepsilon,t)\to(0,t)$: the cube keeps $t$.

\begin{maintheorem}[Orbit cubes]\label{thm:B}
Let $Z$ be $X_m$ with $K=\SU(m)$, $Y_m$ with $K=\SU(m)\times\SU(m)$, or the space
$S_m$ of complete skew forms on $\C^{2m}$ with $K=\SU(2m)$, $m\ge2$.
\begin{enumerate}[label=\textup{(\roman*)}]
\item $Z/K$ is the cube $[0,1]^{m-1}$, with coordinates extending the spectral
gaps $\sigma_{k+1}/\sigma_k$; for $X_m$ and $Y_m$ they are the functions
$\varphi_k$. The inverse image of the facet $u_k=0$ is the $k$-th boundary divisor, the facet
$u_k=1$ is a collision of adjacent spectral values, the vertex $(1,\dots,1)$ represents the
zero section $M/\mu_m$ of Theorem~\ref{thm:tangent-simplex}, and $(0,\dots,0)$ represents
the closed orbit of complete flags, of pairs of complete flags, respectively of
flags of even-dimensional subspaces.
\item There is an explicit continuous section $u\mapsto x(u)$, and its stabiliser
$H_u$ is determined by the \emph{levels} and \emph{blocks} of $u$. The levels are
the maximal intervals of indices in $\{1,\dots,m\}$ not separated by a zero
coordinate (the indices $s$ and $s+1$ are separated when $u_s=0$); the blocks are the
maximal intervals of indices $\{t,\dots,t'\}$ with $u_s=1$ for $t\le s<t'$,
singletons included. The stabiliser consists of
level-wise scalars times orthogonal, unitary, respectively compact symplectic
block matrices \textup{(Theorems~\ref{thm:cube}, \ref{thm:collineations}
and~\ref{thm:skew})}.
\item $H_u$ is generated by the principal stabiliser and the \emph{facet groups}
of the facets containing $u$: a circle for each boundary facet, and
$\SO(2)$, $\Delta\SU(2)$ or $\mathrm{Sp}(2)$ for each collision wall in the
respective families. Moreover, $Z\cong(K\times[0,1]^{m-1})/\!\sim$, with
$(g,u)\sim(gh,u)$ for $h\in H_u$.
\end{enumerate}
\end{maintheorem}

The general theory of spherical varieties and moment maps already shows that
orbit spaces of this kind are polytopes \cite{Kirwan,Brion}; Timashev \cite{Timashev}
identifies the compact-group quotient of a spherical homogeneous space with
its valuation cone and relates their stratifications; Stor \cite{Stor} treats
symmetric spaces and the triple space. Together with the quadric picture and
Theorem~\ref{thm:C-intro}, Theorem~\ref{thm:B} gives an orbit cube for every
irreducible Hermitian symmetric space of tube type and rank at least two (Remark~\ref{rem:tube}). It is explicit: compound matrices give
global coordinates, the stabilisers are computed as subgroups, and the facet groups
give a non-abelian counterpart to reconstruction from characteristic facet
data in toric topology \cite{DJ,BP}. Here the stabilisers need not be tori,
and the full subgroups, including their finite components, enter the reconstruction.

\subsection*{The cubic series}
For $m=3$ the four cubic norms of Theorem~\ref{thm:tangent-simplex} (symmetric and
general $3\times3$ determinants, the Pfaffian of $6\times6$ skew matrices and the
exceptional cubic) are the norms of the complexified Jordan algebras
$J=J_3(\mathbb A)\otimes\C$ of $3\times3$ Hermitian matrices over
$\mathbb A=\R,\C,\mathbb H,\mathbb O$, $d=\dim\mathbb A$. Their loci of rank one are
the four \emph{Severi varieties} $\Sigma$: the Veronese surface in $\PP^5$, the
Segre variety $\PP^2\times\PP^2\subset\PP^8$, the Grassmannian $G(2,6)\subset\PP^{14}$
and the Cartan variety $E_6/P\subset\PP^{26}$. Zak showed that these four are the
extremal smooth varieties whose secant lines do not fill the ambient space
\cite{Zak,LVdV}, and they are the complexifications of the projective planes over
$\mathbb A$. The \emph{adjoint} $x\mapsto x^\#$ (the adjugate matrix in the matrix
cases \cite{McC,SV}) is given by quadrics, is its own inverse up to scalars, and is undefined
exactly along $\Sigma$: it is a quadro-quadric \emph{Cremona transformation} of
$\PP(J)$ (Section~\ref{sec:background}), and the closure of its graph is the blow-up $\mathrm{Bl}_\Sigma\PP(J)$
\cite{ESB}. Section~\ref{sec:background} recalls these facts.

\begin{maintheorem}[The cubic series]\label{thm:C-intro}
For each $\mathbb A$, the orbit space of $\mathrm{Bl}_\Sigma\PP(J)$ under the compact
group $K=\SU(3),\ \SU(3)^2,\ \SU(6),\ E_6$ is a square.
\begin{enumerate}[label=\textup{(\roman*)}]
\item The inverse images of the two boundary sides are the exceptional divisor $E$ and the strict
transform $\widetilde D$ of the cubic; the Cremona involution exchanges them and
reflects the square in its diagonal.
\item The fibre of $E$ is $\PP^{d+1}$, on which the isotropy group acts through
$\SO(d+2)$: the exceptional side of the square is the orbit interval of the quadric
in $\PP^{d+1}$ of \cite{LSV}, from the quadric to $\PP^{d+1}_\R$.
\item The identity components of the stabilisers follow the Freudenthal magic
square \cite{BS,Baez}: in the interior they are
$1,T^2,\mathrm{Sp}(1)^3,\mathrm{Spin}(8)$; on the relative interiors of the
collision walls they are $\SO(2),U(2),\mathrm{Sp}(2)\times\mathrm{Sp}(1),\mathrm{Spin}(9)$;
and at the zero section they are $\SO(3),\SU(3),\mathrm{Sp}(3),F_4$.
The full stabilisers in the classical cases are those of Theorem~\ref{thm:B}.
\end{enumerate}
\end{maintheorem}

For a point $([y_1],[y_2])$ of the closed graph, the square coordinates are
$s_2(y_i)/s_1(y_i)$, $i=1,2$. Over the invertible locus one may take
$y_1=x$ and $y_2=x^\#$ (Figure~\ref{fig:square}). For $\mathbb A=\R,\C,\mathbb H$ this is
Theorem~\ref{thm:B} with $m=3$ (complete conics, collineations and skew forms); the
point is the uniform Jordan-algebraic proof, which includes the exceptional case and
shows the Cremona symmetry and the quadric picture on the exceptional side.

\subsection*{Conjugation}
The two involutions of \cite{LSV}, monodromy and complex conjugation, play
different roles: the first describes the complement of $Q$, the second gives the
quotient $S^4$. On $T\PP^n_\R=\PP^n_\C\setminus Q$, conjugation is the fibrewise
antipodal map. Proposition~\ref{prop:real} shows that this survives on every
compactification above: there is a $K$-equivariant real structure $\sigma$,
built from conjugation and the Cremona map, which is the fibrewise antipodal map of
the tangent bundle, has the zero section as its fixed set, and reverses the cube
coordinates. Its quotient is a manifold only for the conic, where it is the
Arnold--Kuiper--Massey sphere. The higher spheres of Arnold, Atiyah--Witten and
Atiyah--Berndt, $\PP^2_{\mathbb H}/U(1)=S^7$ and
$\PP^2_{\mathbb O}/\mathrm{Sp}(1)=S^{13}$ \cite{Arnold99,AW,AB}, come from a
different mechanism: cohomogeneity-one actions of the groups
$\SO(3),\SU(3),\mathrm{Sp}(3),F_4$, which are our zero-section stabilisers
$H_{\mathbb A}$. In the complexified form of Atiyah and Berndt
\cite[Thm.~B]{AB} these groups act on the Severi varieties, which are the blow-up
centres of Theorem~\ref{thm:C-intro}.

\subsection*{Organisation}
Section~\ref{sec:akm} recalls the quadratic model, and Section~\ref{sec:background}
collects background on spectral values, Jordan algebras, complete quadrics and Severi
varieties, with references. Section~\ref{sec:principle}
proves Theorem~\ref{thm:tangent-simplex}. Section~\ref{sec:cube} proves
Theorem~\ref{thm:B}, Section~\ref{sec:cubic} Theorem~\ref{thm:C-intro}, and
Section~\ref{sec:real} treats the real structure. Section~\ref{sec:conj} lists
further directions.

\section{The quadratic model}\label{sec:akm}
Arnold recalled that, according to Rokhlin, Pontryagin knew the theorem in the
1930s \cite{ArnoldPoly}. Arnold used it in print in 1971 \cite{Arnold}. Massey
\cite{Massey} and Kuiper \cite{Kuiper} subsequently published proofs. Arnold,
Atiyah--Berndt and Atiyah--Witten later found the quaternionic and octonionic versions \cite{Arnold99,AB,AW}. We
recall the part of \cite{LSV} used below.

\paragraph{Milnor fibre and complement.} Let $f:\C^{N+1}\to\C$ be homogeneous of
degree $d$, with global Milnor fibre $F=\{f=1\}$ and monodromy
$h(z)=e^{2\pi i/d}z$. Since $F$ meets each $\C^*$-orbit in $V\setminus f^{-1}(0)$
in $d$ points,
\begin{equation}\label{eq:milnor-quotient}
\PP^N\setminus\PP(f^{-1}(0))=F/\langle h\rangle,
\end{equation}
a relation used by L\^e--Ch\'eniot and by Libgober \cite{Le-Cheniot,Libgober}. Let
$Q=\{z_0^2+\dots+z_n^2=0\}\subset\PP^n_\C$ and $\Pi=\PP^n_\R$.

\begin{theorem}[{\cite[Thm.~1.1]{LSV}}]\label{thm:tangent}
$\PP^n_\C\setminus Q$ is diffeomorphic to $T\PP^n_\R$, with zero section $\Pi$.
\end{theorem}
\begin{proof}
Write $z=u+iv$. Then $\{z\cdot z=1\}=\{|u|^2-|v|^2=1,\ u\cdot v=0\}$, and
$(u,v)\mapsto(u/|u|,v)$ identifies it with $TS^n$. The monodromy $z\mapsto-z$ is
the differential of the antipodal map, so \eqref{eq:milnor-quotient} gives
$T(S^n/\pm1)$. The real points are $v=0$.
\end{proof}

In these coordinates complex conjugation is $(u,v)\mapsto(u,-v)$, the fibrewise
antipodal map of $T\PP^n_\R$; it fixes the zero section and is not a deck
transformation of the Milnor fibration.

\paragraph{The orbit interval.} Assume $n\ge2$. The group $\SO(n+1)$ preserves $Q$ and $\Pi$. Its
principal orbits are the flag manifolds $F_+^{n+1}(2,1)$ of oriented $2$-planes in
$\R^{n+1}$ with a line in each, which fibre over $Q\cong G^+_{n+1,2}$ with fibre a
circle and over $\Pi$ with fibre $S^{n-1}$.

\begin{theorem}[{\cite[Thm.~1.5, Thm.~2.3]{LSV}}]\label{thm:coh1}
Let $n\ge2$. The action of $\SO(n+1)$ on $\PP^n_\C$ is isometric for the Fubini--Study metric,
hyperpolar and of cohomogeneity one, with orbit space an interval whose ends are
$Q$ and $\Pi$; each special orbit is the focal set of the other. Thus $\PP^n_\C$ is
the double mapping cylinder of $Q\leftarrow F_+^{n+1}(2,1)\to\Pi$. The invariant
$t=|z\cdot z|/\|z\|^2\in[0,1]$ is a coordinate on the orbit space, with $t=0$ on
$Q$ and $t=1$ on $\Pi$.
\end{theorem}

Here \emph{hyperpolar} means that a flat totally geodesic section meets every
orbit orthogonally. The double mapping cylinder is obtained from
$G/H\times[0,1]$ by collapsing its ends along $G/H\to G/K_\pm$.
A compact cohomogeneity-one manifold with interval quotient is described by
its group diagram $H\subset K_\pm\subset G$ \cite{Mostert,GZ}; the principal
orbits here belong to Takagi's homogeneous hypersurfaces
\cite{Takagi,Kollross}.

\paragraph{Back to $\PP^2_\C$.} For $n=2$, conjugation $j$ commutes with $\SO(3)$,
preserves every orbit, fixes $\Pi$ and acts freely elsewhere. Along the normal
geodesic $\cos s\,e_1+i\sin s\,e_2$ the isotropy groups of $\SO(3)$ on
$\PP^2_\C/j$ are $O(2)_{e_1}$ at $\Pi$, $O(2)_{e_3}$ at $Q/j\cong\PP^2_\R$, and
$(\mathbb Z/2)^2$ at the principal orbits. These are the data of $\SO(3)$ acting by
conjugation on the unit sphere $S^4$ of traceless real symmetric $3\times3$
matrices. Near $\Pi$, $j$ acts by $-1$ on the normal planes and $\R^2/\pm1$ is again
a plane, so $\PP^2_\C/j$ is a manifold with the group diagram of $S^4$, and the two
are equivariantly homeomorphic; \cite[Thm.~3.4]{LSV} gives an explicit real
algebraic equivariant map from $\PP^2_\C$ inducing a diffeomorphism on the quotient. For $n\ge3$ the normal slice $\R^n/\pm1$ is not a
manifold.

\paragraph{Complexification and tangent bundles.} Let $U$ be a compact connected
Lie group, $H\subset U$ closed, $\mathfrak u=\mathfrak h\oplus\mathfrak m$ the orthogonal splitting for an
$\mathrm{Ad}(U)$-invariant inner product, so that $\mathfrak m$ is
$\mathrm{Ad}(H)$-invariant, and $U_\C\supset H_\C$ compatible complexifications, $H_\C$ including all
components of $H$. By Mostow's decomposition theorem \cite{MostowFib,Mostow},
\[
U\times_H\mathfrak m\longrightarrow U_\C/H_\C,\qquad [u,X]\longmapsto u\exp(iX)H_\C,
\]
is a $U$-equivariant diffeomorphism, and $U\times_H\mathfrak m=T(U/H)$. For
symmetric $U/H$ this is the Grauert tube of infinite radius \cite{GS,LS,BHH}: the
complex structure that $T(U/H)$ inherits as the complexification of $U/H$.

\section{Background}\label{sec:background}
This section collects the notions from matrix analysis, Jordan theory and
algebraic geometry used below.

\paragraph{Spectral values of matrices.} Every complex $m\times m$ matrix can be
written $M=A\Sigma B^*$ with $A,B$ unitary and
$\Sigma=\operatorname{diag}(\sigma_1\ge\dots\ge\sigma_m\ge0)$; the $\sigma_j$ are
the \emph{singular values} of $M$, the square roots of the eigenvalues of $MM^*$,
and they are complete invariants for the action $M\mapsto AMB^{-1}$ of
$U(m)\times U(m)$ (singular value decomposition). If $S$ is symmetric one can take
$B=\overline A$: this is \emph{Takagi's factorisation} $S=U\Sigma U^t$, so the
singular values are complete invariants for unitary congruence $S\mapsto USU^t$
\cite{HornJohnson}. A skew matrix $S$ of size $2m$ can be written
$S=U(\sigma_1J\oplus\dots\oplus\sigma_mJ)U^t$ with
$J=\bigl(\begin{smallmatrix}0&1\\-1&0\end{smallmatrix}\bigr)$, $U$ unitary and
$\sigma_1\ge\dots\ge\sigma_m\ge0$ (Youla's normal form \cite{Youla}). In each case
we call the $\sigma_j$ the \emph{spectral values}. The absolute value of the
determinant, respectively of the Pfaffian, is their product, and the rank is the
number of nonzero values (twice that number for skew matrices). We say that spectral
values \emph{collide} when two adjacent ones are equal, and that they \emph{vanish}
when they are zero, that is, when the matrix drops rank.

\paragraph{Jordan algebras.} A \emph{Jordan algebra} is a commutative algebra
satisfying $(x^2\circ y)\circ x=x^2\circ(y\circ x)$; the model is the space of real
symmetric matrices with $X\circ Y=\frac12(XY+YX)$. Let $\mathbb O$ be the octonions,
with conjugation $z\mapsto\bar z$ and norm $|z|^2=z\bar z$. The \emph{Albert
algebra} $J_3(\mathbb O)$ is the $27$-dimensional real vector space of Hermitian
octonionic matrices
\[
X=\begin{pmatrix} a_1& z_3& \bar z_2\\ \bar z_3& a_2& z_1\\ z_2& \bar z_1& a_3\end{pmatrix},
\qquad a_i\in\R,\ z_i\in\mathbb O,
\]
with the product $X\circ Y=\frac12(XY+YX)$. It is a Jordan algebra, although
$\mathbb O$ is not associative. It has the trace
$\operatorname{tr}X=a_1+a_2+a_3$, the trace form $T(X,Y)=\operatorname{tr}(X\circ
Y)$, and the cubic norm
\[
N(X)=a_1a_2a_3+2\operatorname{Re}(z_1z_2z_3)-a_1|z_1|^2-a_2|z_2|^2-a_3|z_3|^2,
\]
which is well defined because the real part of a product of three octonions does
not depend on the bracketing. The same formulas with $\mathbb A=\R,\C,\mathbb H$ in
place of $\mathbb O$ define $J_3(\mathbb A)$, of dimension $3d+3$,
$d=\dim\mathbb A$, and $N$ is then the determinant (for $\mathbb H$, the Moore
determinant \cite{Aslaksen}). The \emph{complex Albert algebra} is
$J_\C=J_3(\mathbb O)\otimes_\R\C$, with the complex-bilinear extensions of the
product and of $T$, the complex cubic extension of $N$, and with the complex conjugation $\tau$ fixing
$J_3(\mathbb O)$. The group of complex-linear maps of $J_\C$ preserving $N$ is
$E_6(\C)$, its intersection with the unitary group of the Hermitian form
$T(x,\tau y)$ is the compact group $E_6$, and the automorphism group of
$J_3(\mathbb O)$ is the compact group $F_4$. The algebra was introduced by Albert
\cite{Albert}, following Jordan, von Neumann and Wigner \cite{JvNW}; for everything
in this paragraph and the next see Springer--Veldkamp \cite{SV}, Baez
\cite[\S3.4]{Baez}, McCrimmon \cite{McC} and Faraut--Kor\'anyi \cite{FK}.

\paragraph{Frames, spectral theorem and Peirce decomposition.} A nonzero idempotent $c$ is
\emph{primitive} if it is not a sum of two nonzero orthogonal idempotents. A \emph{Jordan
frame} is a triple of orthogonal primitive idempotents with sum the identity; the
diagonal matrix units $e_1,e_2,e_3$ form one, and $e=e_1+e_2+e_3$. Every element of
$J_3(\mathbb A)$ is $k(\lambda_1e_1+\lambda_2e_2+\lambda_3e_3)$ with $k$ an
automorphism and $\lambda_i$ real: the spectral theorem. On the complexification
$J=J_3(\mathbb A)\otimes\C$ the compact group $K$ of Theorem~\ref{thm:tangent-simplex}
plays the role of the unitary group, and every $x\in J$ is
$\alpha\,k(s_1e_1+s_2e_2+s_3e_3)$ with $k\in K$, $|\alpha|=1$ and
$s_1\ge s_2\ge s_3\ge0$ unique; in the matrix cases this is Takagi's factorisation,
the singular value decomposition and Youla's normal form. Conceptually, the spaces
$V$ of Theorem~\ref{thm:tangent-simplex} are the holomorphic tangent spaces of the
four series of bounded symmetric domains of \emph{tube type}, the higher-dimensional
analogues of the upper half-plane (for instance Siegel's space of symmetric matrices
with positive definite imaginary part); the isotropy representation is
\emph{polar} in the sense of Dadok \cite{Dadok}, the diagonal elements forming a
linear section that meets every orbit orthogonally, and the decomposition above is
the spectral theorem for Jordan triple systems \cite{Loos,Roos,FK}. Finally, for an
idempotent $c$ the multiplication $y\mapsto c\circ y$ has spectrum contained in $\{0,\frac12,1\}$,
and $J=J_1(c)\oplus J_{1/2}(c)\oplus J_0(c)$ is the \emph{Peirce decomposition} \cite{Jacobson,McC,FK}. For
$c=e_1$, $J_1(e_1)=\C e_1$, $J_{1/2}(e_1)$ consists of the off-diagonal entries of the
first row and column (dimension $2d$), and $J_0(e_1)$ is the lower-right
$2\times2$ Hermitian block (dimension $d+2$). The latter is a \emph{spin factor}: its
norm $q$, the determinant of the $2\times2$ block, is a nondegenerate quadratic form
in $d+2$ variables.

\paragraph{Compound matrices.} The $k$-th \emph{compound} $\Lambda^kM$ of an
$m\times m$ matrix is the $\binom mk\times\binom mk$ matrix of its $k\times k$ minors
$\det M_{IJ}$, the matrix of the induced map on $\Lambda^k\C^m$. By the
Cauchy--Binet formula $\Lambda^k(MN)=\Lambda^kM\,\Lambda^kN$; also
$\Lambda^k(M^t)=(\Lambda^kM)^t$, so compounds of symmetric matrices are symmetric;
the singular values of $\Lambda^kM$ are the products of $k$ singular values of $M$;
and $\Lambda^{m-1}M$ is, up to signs and complementary indexing, the cofactor matrix,
the transpose of the adjugate \cite{HornJohnson}.

\paragraph{Complete quadrics and wonderful compactifications.} A nonsingular
symmetric $S$ defines a smooth quadric $\{v^tSv=0\}\subset\PP^{m-1}$; its dual
quadric, the set of tangent hyperplanes, is given by $S^{-1}$, and $\Lambda^kS$
defines the quadric of $(k-1)$-planes tangent to it, in the Pl\"ucker embedding of
the Grassmannian. When $S$ degenerates these quadrics degenerate in different ways,
and the limit of the tuple $([\Lambda^kS])_k$ records a flag together with smooth
quadrics on its successive quotients. This is the space $X_m$ of \emph{complete
quadrics}. For conics ($m=3$) there are three kinds of complete conics: smooth
conics; pairs of distinct lines with their meeting point marked; and double lines
with two marked points, possibly equal. Chasles and Schubert used complete conics to
count the $3264$ conics tangent to five general conics; see Eisenbud--Harris
\cite[Ch.~8]{EH} for a modern account, and \cite{Vainsencher,Thaddeus} for complete
quadrics and complete collineations in general. De Concini and Procesi \cite{DCP}
placed these spaces in a general setting. Let $G$ be a complex semisimple adjoint
group, $\theta$ an involution and $H=G^\theta$. The \emph{wonderful compactification} of $G/H$ is characterised among smooth
projective $G$-equivariant compactifications by the following properties.
Its boundary consists of $r$ smooth divisors with normal crossings, where $r$ is
the rank of $G/H$. The $G$-orbit closures are precisely the intersections of
boundary divisors, including the empty intersection, which is the whole space. The closed orbit is the intersection of all of
them. Complete quadrics form the wonderful compactification of
$\PGL_m/\mathrm{PO}_m$, the space of smooth quadrics, complete collineations
that of $\PGL_m=(\PGL_m\times\PGL_m)/\Delta$, and complete skew forms that of
$\PGL_{2m}/\mathrm{PSp}_{2m}$, the space of symplectic forms
\cite{Thaddeus,Massarenti}. Wonderful compactifications are
\emph{spherical}: a Borel subgroup has an open orbit. For the orbit geometry of
compact groups on spherical varieties see \cite{Kirwan,Brion,TimashevBook}.

\paragraph{Severi varieties and the Cremona transformation.} The \emph{secant
variety} of a projective variety is the closure of the union of its secant lines.
For a smooth nondegenerate $X^n\subset\PP^N$ one expects it to fill $\PP^N$ when
$N\le2n+1$. Zak proved that if it does not, then $N\ge\frac32n+2$, and that in the
extremal case $N=\frac32n+2$ there are exactly four such varieties, the
\emph{Severi varieties}: the Veronese surface $\PP^2\subset\PP^5$, the Segre variety
$\PP^2\times\PP^2\subset\PP^8$, the Grassmannian $G(2,6)\subset\PP^{14}$ and the
Cartan variety $E_6/P\subset\PP^{26}$, of dimensions $2d=2,4,8,16$
\cite{Zak,LVdV}. Each is the locus $\Sigma\subset\PP(J)$ of rank-one elements of
$J=J_3(\mathbb A)\otimes\C$, its secant variety is the cubic $\{N=0\}$ of elements
of rank at most two, and its real points form the projective plane $\PP^2(\mathbb A)$
of rank-one idempotents, so that $\Sigma$ is a complexification of $\PP^2(\mathbb A)$
\cite{AB}. The \emph{adjoint} $x^\#$ is defined by $T(x^\#,y)=dN_x(y)$; in the matrix
cases it is the adjugate \cite{McC,SV}. A \emph{Cremona transformation} of
$\PP^N$ is a birational map $\PP^N\dashrightarrow\PP^N$; it is
\emph{quadro-quadric} if both the map and its inverse are given by homogeneous
polynomials of degree two. The adjoint is quadratic and satisfies $(x^\#)^\#=N(x)x$, so $[x]\mapsto[x^\#]$ is a quadro-quadric
Cremona transformation of $\PP(J)$ which is its own inverse. It is undefined exactly
along $\Sigma$ and contracts the cubic onto $\Sigma$. Ein and Shepherd-Barron showed that these are the
only quadro-quadric Cremona transformations with smooth irreducible base locus, up to
projective equivalence
\cite{ESB}. The closure of its graph is the \emph{blow-up}
$\mathrm{Bl}_\Sigma\PP(J)$, in which each point of $\Sigma$ is replaced by the
projective space of normal directions to $\Sigma$ there, the \emph{exceptional
divisor}; the \emph{strict transform} of the cubic is the closure of its part
off $\Sigma$.

\section{Homogeneous Milnor fibres}\label{sec:principle}

\begin{proposition}\label{thm:homog}
Let $V$ be a complex representation of $U_\C$ and $f:V\to\C$ a nonzero homogeneous polynomial of degree
$d>0$. Suppose that for some $v_0\in f^{-1}(1)$ the orbit map induces an isomorphism
\begin{equation}\tag{$\ast$}
U_\C/H_\C\longrightarrow f^{-1}(1),\qquad gH_\C\longmapsto g\cdot v_0 .
\end{equation}
Then $f^{-1}(1)$ is $U$-equivariantly diffeomorphic to $T(U/H)$, multiplication by
$\zeta=e^{2\pi i/d}$ is a free action of $\mu_d$ representing the monodromy, and
$f^{-1}(1)/\mu_d\cong\PP(V)\setminus\PP(f^{-1}(0))$.
\end{proposition}
\begin{proof}
The first assertion is Mostow's decomposition composed with $(\ast)$. If
$\zeta^kx=x$ with $x\ne0$ then $\zeta^k=1$, so $\mu_d$ acts freely. Projectivisation
$F\to\PP(V)\setminus\PP(f^{-1}(0))$ is onto, its fibres are the $\mu_d$-orbits, and
it is a local diffeomorphism because, by Euler's identity, the radial line $\C x$
meets $T_xF=\ker df_x$ trivially. The path $e^{i\theta/d}x$ is a lift of the loop $e^{i\theta}$ realising the
transport, and it ends at $\zeta x$.
\end{proof}

Hypothesis $(\ast)$ forces $f$ to be $U_\C$-invariant. To identify the projective
complement as a tangent bundle one needs compatibility with the monodromy, which
comes from the normaliser.

\begin{lemma}\label{lem:normalizer}
For $n\in N_U(H)$ the maps $a_n(uH)=unH$ and $b_n(gH_\C)=gnH_\C$ are well defined,
and the Mostow diffeomorphism $\Psi[u,X]=u\exp(iX)H_\C$ satisfies
$\Psi\circ da_n=b_n\circ\Psi$.
\end{lemma}
\begin{proof}
$N_U(H)$ preserves $\mathfrak h$ and $\mathfrak m$. Differentiating
$a_n(u\exp(tX)H)=un\exp(t\mathrm{Ad}(n^{-1})X)H$ gives
$da_n[u,X]=[un,\mathrm{Ad}(n^{-1})X]$, and
$\Psi[un,\mathrm{Ad}(n^{-1})X]=u\exp(iX)nH_\C$.
\end{proof}

\begin{proposition}\label{prop:principle}
Under the hypotheses of Proposition~\ref{thm:homog}, let $x_0\in F$ minimise a
$U$-invariant Hermitian norm, $H_0=U_{x_0}$ and $M=U\cdot x_0$. Then $M$ is the set
of minima, $\zeta M=M$, $\mu_d$ acts freely on $M$, and under $F\cong TM$ the
monodromy is the differential of this action. Hence
$\PP(V)\setminus\PP(f^{-1}(0))\cong T(M/\mu_d)$. If $U$ is simply connected and $H$
connected, $\pi_1(M/\mu_d)=\mathbb Z/d$.
\end{proposition}
\begin{proof}
The orbit $F$ is closed, so $\rho=\|x\|^2$ is proper on $F$. For $X\in\mathfrak u$
let $A=iX$, acting on $V$, a Hermitian operator; then
$\frac{d^2}{dt^2}\|\exp(tA)x\|^2=4\|A\exp(tA)x\|^2\ge0$. By the argument of
Kempf and Ness on vectors of minimal length in closed orbits \cite{KN} and the polar decomposition $U_\C=U\exp(i\mathfrak u)$, a
critical point of $\rho|_F$ is a global minimum, and if $x_0$ and
$u\exp(iX)x_0$ are both minima then $Ax_0=0$, so the minima form $M=U\cdot x_0$ and
$(U_\C)_{x_0}=(H_0)_\C$. Scalar multiplication by $\zeta$ preserves $F$, the norm and
$M$; choose $n\in U$ with $\zeta x_0=nx_0$. Since scalars commute with $U$,
$n\in N_U(H_0)$, and under $F=U_\C/(H_0)_\C$ multiplication by $\zeta$ is right
multiplication by $n$, which is $da_n$ by Lemma~\ref{lem:normalizer}. Its
nontrivial powers have no fixed points on $M$, and $TM/\mu_d=T(M/\mu_d)$. The
fundamental group: $U/H\simeq F\simeq M$, so $M$ is simply connected when $U$ is simply
connected and $H$ connected, and the quotient by the free action has fundamental group $\mu_d$.
\end{proof}

\begin{proposition}\label{prop:local-global}
In the situation of Proposition~\ref{prop:principle}, let $c_0=\min_F\|x\|^2$. Then
$\rho$ is a proper Morse--Bott function on $F$ with critical set $M$, and for
$\epsilon\ne0$ and $\delta|\epsilon|^{-1/d}>\sqrt{c_0}$ the compact fibre
$f^{-1}(\epsilon)\cap\overline B_\delta$ is $U\times\mu_d$-equivariantly
diffeomorphic to the disc bundle $D(TM)$, its boundary to the sphere bundle, and
its scalar monodromy to the restriction of $da_n$.
\end{proposition}
\begin{proof}
Put $\mathfrak m_0=\mathfrak h_0^\perp$ in $\mathfrak u$. At $x_0$ the Hessian of $\rho$ in the normal directions $iXx_0$, $X\in\mathfrak m_0$,
is $4\|iXx_0\|^2$, which is positive since $Xx_0=0$ would give
$X\in\mathfrak h_0$; translating by $U$ gives the Morse--Bott property. At every point of $M$ one has the real splitting
$TF|_M=TM\oplus iTM$. Multiplication by $i$ identifies $TM$ with the normal
bundle $\nu(M,F)$; this identification commutes with $U$ and with scalar
monodromy, whose restriction to $M$ has differential as in
Lemma~\ref{lem:normalizer}. The equivariant Morse--Bott lemma therefore
identifies a small sublevel set with $D(TM)$, and the normalised gradient flow of $\rho$, which has no
critical points outside $M$, extends this to every level above $c_0$. Scaling by
$\lambda$ with $\lambda^d=\epsilon$ identifies $F\cap\overline
B_{\delta|\epsilon|^{-1/d}}$ with $f^{-1}(\epsilon)\cap\overline B_\delta$,
commuting with $U$ and with $x\mapsto e^{i\theta/d}x$.
\end{proof}

\paragraph{The examples.} In each case we give $U$, $H$, $f$ and the base point;
$(\ast)$ is classical.
\begin{enumerate}[label=(\arabic*),nosep,leftmargin=*]
\item \emph{Quadrics.} $\SO(n+1)\supset\SO(n)$, $f=z\cdot z$ on $\C^{n+1}$, $x_0=e_0$:
$F\cong TS^n$.
\item \emph{Symmetric determinants.} $\SU(m)\supset\SO(m)$, $g\cdot S=gSg^t$ on
$\Sym^2\C^m$, $f=\det$, $x_0=I$: every nondegenerate symmetric matrix of determinant
one is $BB^t$ with $B\in\SL_m(\C)$, and the stabiliser is $\SO_m(\C)$.
\item \emph{Determinants.} $\SU(m)^2\supset\Delta\SU(m)$, $(g,h)\cdot X=gXh^{-1}$ on
$M_m(\C)$: $F=\SL_m(\C)\cong T\SU(m)$, the polar decomposition.
\item \emph{Pfaffians.} $\SU(2m)\supset\mathrm{Sp}(m)$, $g\cdot S=gSg^t$ on
$\Lambda^2\C^{2m}$, $f=\operatorname{Pf}$, $x_0=J_m=J^{\oplus m}$: every nondegenerate skew $S$ is
$BJ_mB^t$ with $\operatorname{Pf}S=\det B$, and the stabiliser is $\mathrm{Sp}_{2m}(\C)$.
\item \emph{The exceptional cubic.} $E_6\supset F_4$ on the complex Albert algebra
$J_\C$, $f=N$ the cubic norm, $x_0=e$ the identity. For positive $s_1,s_2,s_3$ of
product one, the Peirce scaling $T_s$, equal to $s_i$ on $\C e_i$ and to
$\sqrt{s_is_j}$ on the off-diagonal Peirce space $J_{ij}$, preserves $N$
\cite[Eq.~(2.10)]{Roos}, and is joined to the identity through such scalings; hence
$T_s\in E_6(\C)$ and $T_se=\sum s_ie_i$. With the spectral theorem (see
\textup{(J3)} in Section~\ref{sec:cubic}), this gives transitivity on $\{N=1\}$.
An element of $E_6(\C)$ fixing $e$ preserves the trace form and the adjoint, hence
squares and the Jordan product, so the stabiliser is $F_4(\C)$ \cite{SK}.
\end{enumerate}
For $\SU(3)$ acting on $\mathfrak{sl}_3(\C)$ by conjugation, $(\ast)$ fails:
$\{\det=1\}$ contains several orbits, separated by $\operatorname{tr}x^2$.

For even $m$ the monodromy of the symmetric determinant is not given by a central
element of $\SU(m)$, and we make the normaliser explicit.

\begin{proposition}\label{thm:A}
Let $F=\{S\in\Sym^2\C^m:\det S=1\}$ and $M=\{W\in F:WW^*=I\}$. Then
$[U,P]\mapsto UPU^t$ is an $\SU(m)$-equivariant diffeomorphism
$\SU(m)\times_{\SO(m)}\Sym^+_0(\R^m)\to F$, where $\Sym^+_0(\R^m)$ is the space of
real positive definite matrices of determinant one, so $F\cong TM$ with
$M\cong\SU(m)/\SO(m)$. The retraction $r_s(S)=(SS^*)^{-s/2}S$ is equivariant and
commutes with the monodromy. If $c^2=e^{2\pi i/m}$ and $R\in O(m)$ has
$\det R=c^{-m}$, then $A=cR\in\SU(m)$ normalises $\SO(m)$, satisfies
$AA^t=e^{2\pi i/m}I$, and in the coordinates $H=\log P$ the monodromy is $[U,H]\mapsto[UA,R^tHR]$, the
differential of the free action $[U]\mapsto[UA]$ on $M$.
\end{proposition}
\begin{proof}
Let $S\in F$ and $P_0=SS^*=S\bar S$. Then $S\bar P_0=P_0S$, so $\varphi(P_0)S=S\varphi(P_0)^t$
for real functions $\varphi$ on the spectrum, and $r_s(S)$ is symmetric of
determinant one; $W=r_1(S)\in M$. By Takagi, $W=UU^t$ with $U\in\SU(m)$ (adjusting a
sign), and then $S=Ue^{H'/2}U^t$ with $e^{H'/2}$ Hermitian and symmetric, hence
real. If $UPU^t=U'P'U'^t$, applying $r_1$ gives $UU^t=U'U'^t$, so
$U^{-1}U'\in\SO(m)$. Smoothness of the inverse follows from that of $r_1$ and of
$S\mapsto(SS^*)^{1/2}$. Equivariance of $r_s$ uses $A^t\bar A=I$ for unitary $A$,
and $r_s(\omega S)=\omega r_s(S)$ for $|\omega|=1$. Finally
$UAe^{R^tHR}A^tU^t=e^{2\pi i/m}Ue^HU^t$, and $[U]\mapsto[UA]$ induces
$W\mapsto e^{2\pi i/m}W$ on $M$; its differential is the displayed map by
Lemma~\ref{lem:normalizer}.
\end{proof}

\begin{proof}[Proof of Theorem~\ref{thm:tangent-simplex}]
(i) The examples verify $(\ast)$, with compact forms the spaces $M$ of the table.
For ordinary determinants the monodromy is the central element $\omega I$,
$\omega^m=1$; for Pfaffians it is the congruence action of $cI$, $c^2=\omega$; in the
exceptional case it is the centre $\mu_3$ of $E_6$. On a diagonal representative with
$\prod s_i=1$ the squared standard Hermitian norm is $\sum s_i^2$ (twice that in the skew case), which by
the AM--GM inequality is minimal exactly when all $s_i$ are equal; so the minimum set is
the equal-value orbit $K\cdot e$. In these cases
Proposition~\ref{prop:principle} applies to the minimum orbit $M=K\cdot e$, and for
symmetric determinants Proposition~\ref{thm:A} gives the monodromy directly. The
local statement is Proposition~\ref{prop:local-global}.

(ii) The four representations are the holomorphic isotropy representations of the
tube-type Hermitian symmetric spaces $\mathrm{Sp}(m,\R)/U(m)$,
$\SU(m,m)/S(U(m)\times U(m))$, $\SO^*(4m)/U(2m)$ and $E_{7(-25)}/E_6U(1)$, which are
polar (Section~\ref{sec:background}); the spectral theorem for the corresponding Jordan triple system \cite[Thms.
2.12--2.13]{Roos} (Takagi, singular value decomposition and Youla's normal form in
the classical cases) shows that two elements lie in the same orbit of
$K\times U(1)$ if and only if their ordered spectral values agree. The central
circle acts by scalars, so projective $K$-orbits are classified by spectral values
up to a common factor. The diagonal representatives give a continuous section from
the compact simplex, so the induced bijection onto the Hausdorff quotient is a
homeomorphism. On a diagonal representative $|f|$ is the product of the spectral
values, so $D$ is the facet $s_r=0$. Every equal-value point of $F$ is $\alpha ke$
with $k\in K$ and $\alpha^d=1$, hence lies in $M$, so the vertex is $M/\mu_d$.
\end{proof}

L\^e proved that for a nonconstant holomorphic germ $f:(\C^{n+1},0)\to(\C,0)$ with
$df_0=0$ the local monodromy has a geometric representative without fixed points
\cite{Le75}; no isolation assumption is needed. This is a geometric form of A'Campo's
theorem that the Lefschetz number of the monodromy vanishes \cite{ACampo}; see
\cite{GLN} for the relation with relative polar curves. For a homogeneous polynomial of
degree $d\ge2$ the scalar representative $x\mapsto e^{2\pi i/d}x$ is already
fixed-point-free. In Theorem~\ref{thm:tangent-simplex} this representative is the
differential of the cyclic action on the compact orbit $M$.

\begin{corollary}\label{cor:Le}
In each case of Theorem~\textup{\ref{thm:tangent-simplex}}, let $h$ be the monodromy of
the global Milnor fibre $F\cong TM$, or of a compact local Milnor fibre $D(TM)$, given by
Propositions~\textup{\ref{prop:principle}}, \textup{\ref{prop:local-global}}
and~\textup{\ref{thm:A}}. Then $h$ is $K$-equivariant, preserves the zero section $M$,
and $h^k$ has no fixed points for $0<k<d$. Consequently the Lefschetz numbers are
\[
\Lambda(h^k)=0\quad(d\nmid k),\qquad \Lambda(h^k)=\chi(M)\quad(d\mid k).
\]
Moreover $\chi(M)=0$ in every case except the symmetric determinant with $m=2$, where
$M=S^2$. Apart from that case, $\chi(F)=0$, every Lefschetz number of the monodromy
vanishes, and its zeta function $\exp\bigl(\sum_{k\ge1}\Lambda(h^k)t^k/k\bigr)$ is
identically $1$. In general it equals $(1-t^d)^{-\chi(M)/d}$, which is $(1-t^2)^{-1}$ for
the conic.
\end{corollary}

\begin{proof}
By Proposition~\ref{prop:principle}, $h^k$ is the differential of $a_n^k$, which has
no fixed points on $M$ for $0<k<d$; a fixed point of $d(a_n^k)$ would lie over a fixed point of
$a_n^k$. Since $h^d$ is multiplication by $\zeta^d=1$, it is the identity. Radial contraction gives an equivariant deformation retraction onto $M$,
both in $TM$ and in its closed disc bundle. Hence
$\Lambda(h^k)=\Lambda(a_n^k)$, which vanishes for $d\nmid k$ by the Lefschetz fixed point
theorem and equals $\chi(M)$ for $d\mid k$. By Hopf and Samelson \cite{HS}, $\chi(U/H)$
is positive if $\operatorname{rank}H=\operatorname{rank}U$ and zero otherwise. Here
$\operatorname{rank}\SO(m)=\lfloor m/2\rfloor<m-1$ for $m\ge3$, $M=\SU(m)$ is a group,
$\operatorname{rank}\mathrm{Sp}(m)=m<2m-1$ and $\operatorname{rank}F_4=4<6$; for $m=2$
the symmetric case gives $M=\SU(2)/\SO(2)=S^2$.
\end{proof}

\section{Orbit cubes}\label{sec:cube}

\paragraph{The model.} For $S\in\Sym^2\C^m$ let $\Lambda^kS\in\Sym^2(\Lambda^k\C^m)$
be its $k$-th compound matrix; $\Lambda^k(gSg^t)=\Lambda^kg\,\Lambda^kS\,
(\Lambda^kg)^t$. With $\Omega=\PP(\Sym^2\C^m)\setminus\{\det=0\}$, the space of
complete quadrics is
\[
X_m=\overline{\bigl\{([\Lambda^1S],\dots,[\Lambda^{m-1}S]):[S]\in\Omega\bigr\}}
\subset\prod_{k=1}^{m-1}\PP\bigl(\Sym^2\Lambda^k\C^m\bigr),
\]
the wonderful compactification of $\PGL_m(\C)/\mathrm{PO}_m(\C)$
\cite{DCP,Vainsencher,Thaddeus}. $K=\SU(m)$ acts on each factor by unitary
congruence. For $m=2$, $X_2=\PP^2$, and $X_3$ is the space of complete conics
$\mathrm{Bl}_V\PP^5$, $V$ the Veronese surface. The singular values of $\Lambda^kS$
are the products of $k$ singular values of $S$, so
\begin{equation}\label{eq:phi-ratios}
\varphi_k([S])=\frac{\sigma_2(\Lambda^kS)}{\sigma_1(\Lambda^kS)}
=\frac{\sigma_{k+1}(S)}{\sigma_k(S)}\qquad([S]\in\Omega),
\end{equation}
and $\varphi=(\varphi_k)$ is the continuous extension of the consecutive ratios to
$X_m$.

\paragraph{The section.} For $u\in[0,1]^{m-1}$ let
$D(u)=\operatorname{diag}(d_1,\dots,d_m)$, $d_j=u_1\cdots u_{j-1}$.

\begin{lemma}\label{lem:monomials}
For $1\le k<m$ and $I=\{i_1<\dots<i_k\}$, put $d_I=\prod_{j\in I}d_j$ and
$[k]=\{1,\dots,k\}$. The diagonal entry of $\Lambda^kD(u)$ at $I$ satisfies
\[
d_I=d_{[k]}m_I(u),\qquad m_I(u)=\prod_{s=1}^k\prod_{t=s}^{i_s-1}u_t .
\]
Hence $T_k(u)=\operatorname{diag}(m_I(u))$ is never zero, $x(u)=([T_k(u)])_k$ is defined
and continuous on the closed cube $[0,1]^{m-1}$, agrees with $([\Lambda^kD(u)])_k$
where these compounds are nonzero, and $x([0,1]^{m-1})\subset X_m$ by density.
\end{lemma}
\begin{proof}
For each $s$, $d_{i_s}=d_s\prod_{t=s}^{i_s-1}u_t$, including when $d_s=0$.
Multiplication gives the identity, and $m_{[k]}=1$.
\end{proof}

Let $L(u)=\{s:u_s=0\}=\{r_1<\dots<r_{\ell-1}\}$, $r_0=0$, $r_\ell=m$. The
\emph{levels} of $u$ are $W_a=\operatorname{span}(e_{r_{a-1}+1},\dots,e_{r_a})$;
within a level, the \emph{blocks} $\beta$ are the maximal intervals of indices
$\{t,\dots,t'\}$ with $u_s=1$ for $t\le s<t'$; a block may be a single index. For $r_{a-1}<t\le r_a$ put
$c_t=\prod_{s=r_{a-1}+1}^{t-1}u_s>0$, and let $q_a=\operatorname{diag}(c_t)$, a
positive diagonal quadric on $W_a$ whose entries are equal exactly on the blocks.

\begin{lemma}[Support]\label{lem:support}
For $1\le k<m$ with $r_a<k\le r_{a+1}$, one has $T_k(u)=e_{[r_a]}^{\,2}\otimes\Lambda^{k-r_a}q_{a+1}$ up
to a positive scalar. In particular $T_k(u)$ has rank one if and only if $u_k=0$.
\end{lemma}
\begin{proof}
$m_I\ne0$ if and only if no interval $[s,i_s-1]$ meets $L(u)$. For $s\le r_a$ this
forces $\{i_1,\dots,i_{r_a}\}=[r_a]$, and for $s>r_a$ it forces
$r_a<i_s\le r_{a+1}$; the surviving entries are
$m_I(u)=\prod_{s=r_a+1}^{k}c_{i_s}/c_s$, with no division by a vanishing coordinate.
There are $\binom{r_{a+1}-r_a}{k-r_a}$ of them, and this number is one exactly when
$k=r_{a+1}$.
\end{proof}

\begin{lemma}\label{lem:proj-stab}
Let $q=\operatorname{diag}(c_1,\dots,c_n)$, $c_t>0$. If $k\in U(n)$ and
$kqk^t=\lambda q$, then $k=zQ$ with $z\in U(1)$ and $Q$ real orthogonal, block
diagonal on the blocks of equal $c_t$.
\end{lemma}
\begin{proof}
$kq^2k^*=|\lambda|^2q^2$, so $|\lambda|=1$ and $k$ preserves the eigenspaces of $q$;
on each, $k_\beta k_\beta^t=\lambda I$, so $k_\beta=z_\beta Q_\beta$ with
$z_\beta^2=\lambda$, and the signs $z_\beta=\pm z$ are absorbed in $Q_\beta$.
\end{proof}

\begin{theorem}[Complete quadrics]\label{thm:cube}
Let $K=\SU(m)$ act on $X_m$, $m\ge2$.
\begin{enumerate}[label=\textup{(\roman*)}]
\item $\varphi:X_m\to[0,1]^{m-1}$ is continuous, $K$-invariant and surjective, its
fibres are the $K$-orbits, and $u\mapsto K\cdot x(u)$ is the inverse homeomorphism
$[0,1]^{m-1}\to X_m/K$.
\item The facet $u_k=0$ is $D_k/K$, $D_k=\{\operatorname{rank}T_k=1\}$ the $k$-th
boundary divisor; $u_k=1$ is the wall where adjacent spectral values within a level
coincide. The vertex $(1,\dots,1)$ is the orbit $M/\mu_m$ of $[I]$, and
$(0,\dots,0)$ is the closed orbit of complete flags.
\item The stabiliser of $x(u)$ is
\[
H_u=\Bigl\{\operatorname{diag}(z_1Q_1,\dots,z_\ell Q_\ell)\in\SU(m):
z_a\in U(1),\ Q_a\in\textstyle\prod_{\beta\subset W_a}O(\beta)\Bigr\},
\]
of dimension $\ell-1+\sum_\beta\binom{|\beta|}2$.
\item $[g,u]\mapsto g\cdot x(u)$ is a $K$-equivariant homeomorphism
$(K\times[0,1]^{m-1})/\!\sim\ \to X_m$, $(g,u)\sim(gh,u)$ for $h\in H_u$.
\end{enumerate}
\end{theorem}

\begin{proof}
(i) Each $\varphi_k$ is a singular-value ratio on a factor on which $K$ acts
unitarily. $T_k(u)$ is diagonal with largest entry $m_{[k]}=1$; every $I\ne[k]$
has $m_I\le u_k$, with equality for $I=[k-1]\cup\{k+1\}$, so $\varphi(x(u))=u$. The
set $K\cdot x([0,1]^{m-1})$ is compact and contains $\Omega$ by Takagi
factorisation, hence contains $X_m$. Since $\varphi\circ x=\mathrm{id}$, every orbit
meets the section exactly once, and the continuous bijection
$X_m/K\to[0,1]^{m-1}$ is a homeomorphism.

(ii) By Lemma~\ref{lem:support}, $T_k(x(u))$ has rank one exactly when $u_k=0$. The
points with a fixed zero set $L$ encode a partial flag with nondegenerate quadrics
on its quotients, and form one $\SL_m(\C)$-orbit $\mathcal O_L$ whose stabiliser
(block upper triangular, with diagonal blocks $z_aQ_a$, $Q_a\in O(n_a,\C)$,
$n_a=\dim W_a$) has dimension $\binom m2+\ell-1$; so $\mathcal O_L$ has codimension
$|L|$, and $D_k=\overline{\mathcal O_{\{k\}}}$ is an irreducible divisor. The walls
follow from \eqref{eq:phi-ratios} and from the level quadrics $q_a$. At $u=0$ all
levels are lines and $x(u)$ is the coordinate flag.

(iii) If $g$ fixes $x(u)$ and $k=r_a\in L(u)$, then $T_k=e_{[r_a]}^2$, so $g$
preserves $W_1\oplus\dots\oplus W_a$ and, being unitary, is block diagonal. If
$\dim W_a\ge2$, then for $k=r_{a-1}+1$, $T_k=e_{[r_{a-1}]}^2\otimes q_a$, so
$g_aq_ag_a^t\in\C q_a$ and Lemma~\ref{lem:proj-stab} gives $g_a=z_aQ_a$. Conversely
such $g$ rescales every $T_k$, since $\Lambda^j(zQ)$ preserves $\Lambda^jq$ up to
$z^{2j}$.

(iv) follows from (i) and (iii): a continuous bijection from a compact space to a
Hausdorff space.
\end{proof}

\paragraph{Facet groups.} Assign to the facets $F^1_k=\{u_k=1\}$ and
$F^0_k=\{u_k=0\}$ of the cube the one-parameter groups
\[
G(F^1_k)=\SO(2)_k,\qquad
G(F^0_k)=U(1)_k=\bigl\{\operatorname{diag}(z^{m-k}I_k,\ z^{-k}I_{m-k})\bigr\},
\]
the rotations of $\operatorname{span}(e_k,e_{k+1})$ and the relative phase of the
first $k$ coordinates against the others. Let
$\Gamma=\{z\operatorname{diag}(\varepsilon_i):\varepsilon_i=\pm1,\
z^m\prod\varepsilon_i=1\}$, the principal stabiliser.

\begin{proposition}\label{prop:facet-generated}
For every $u\in[0,1]^{m-1}$, $H_u=\Gamma\cdot\langle G(F):u\in F\rangle$.
\end{proposition}
\begin{proof}
The rotations $\SO(2)_k$ with $u_k=1$ generate $\prod_\beta\SO(\beta)$. The circles
$U(1)_k$ with $u_k=0$ have linearly independent generators, each with a single jump
between coordinates $k$ and $k+1$, so they generate the identity component $T^0$ of
the group $T$ of level-constant phases of determinant one. Hence
$\langle G(F)\rangle=T^0\prod_\beta\SO(\beta)=H_u^0$ by dimension. A diagonal sign
matrix, made special by a scalar, lies in $\Gamma$ and reduces any element of $H_u$
into $T\prod_\beta\SO(\beta)$. Finally $T/T^0\cong\mathbb Z/g$,
$g=\gcd(\dim W_a)$, and the scalar $e^{2\pi i/m}I\in\Gamma$ meets every component.
\end{proof}

Over a coordinate segment on which only $u_k$ varies and every other coordinate
lies in $(0,1)$, the reconstruction is the
equivariant double mapping cylinder of
$K/\Gamma U(1)_k\leftarrow K/\Gamma\to K/\Gamma\SO(2)_k$, as for the quadric in
Section~\ref{sec:akm}. The cube also has a toric explanation. The \emph{permutohedron} is the convex hull
of the $m!$ permutations of $(1,2,\dots,m)$, and the closure of the orbit of $[I]$
under the complex diagonal torus is the permutohedral toric variety, whose moment
polytope, for a suitable linearisation, is a permutohedron \cite{DCP}. Every $K$-orbit meets it, and the cube is the
permutohedron modulo the symmetric group $S_m$: one of the $m!$ chambers cut out by
the reflection hyperplanes. For $m=3$ the permutohedron is a hexagon, cut by its
three axes of symmetry into six quadrilaterals, one of which is, combinatorially, the
square of Figure~\ref{fig:story}.

For $m=3$ (Figure~\ref{fig:story}), $u_1=0$ is the exceptional divisor of
$\mathrm{Bl}_V\PP^5$, whose fibre $\PP(\Sym^2\C^2)\cong\PP^2$ carries the projective
action of the isotropy group $U(2)$ of the Veronese point: this is the quadric
picture of Section~\ref{sec:akm} for $n=2$, the starting point of this article.

\paragraph{Complete collineations.} Let $K=\SU(m)\times\SU(m)$ act on $M_m(\C)$ by
$(A,B)\cdot M=AMB^{-1}$, and let
$Y_m\subset\prod_k\PP(\Lambda^k\C^m\otimes(\Lambda^k\C^m)^*)$ be the closure of the
compound tuples of invertible $M$, the wonderful compactification of $\PGL_m(\C)$
\cite{DCP,Thaddeus}. The section, levels, blocks and quadrics are as above, with
$D(u)$ regarded as a matrix.

\begin{lemma}\label{lem:proj-stab-lr}
For $q=\operatorname{diag}(c_t)$ with $c_t>0$,
$\{(A,B)\in U(n)^2:AqB^{-1}\in\C q\}=\{(A,zA):z\in U(1),\
A\in\prod_\beta U(\beta)\}$.
\end{lemma}
\begin{proof}
$Aq^2A^*=|\lambda|^2q^2$ gives $|\lambda|=1$ and $[A,q]=0$; then $qAB^*=\lambda q$
and $B=\bar\lambda A$.
\end{proof}

\begin{theorem}[Complete collineations]\label{thm:collineations}
Let $m\ge2$.
\begin{enumerate}[label=\textup{(\roman*)}]
\item $\varphi:Y_m\to[0,1]^{m-1}$ identifies $Y_m/K$ with the cube, as in
Theorem~\ref{thm:cube}(i),(ii); the vertex $(1,\dots,1)$ is
$\mathrm{PSU}(m)$ and $(0,\dots,0)$ is $\mathrm{Fl}(\C^m)\times\mathrm{Fl}(\C^m)$.
\item The stabiliser of $x(u)$ is
\[
H_u=\bigl\{(A,ZA):A\in\textstyle\prod_\beta U(\beta),\
Z=\operatorname{diag}(z_aI_{W_a}),\ \det A=\det ZA=1\bigr\},
\]
of dimension $\sum_\beta|\beta|^2+\ell-2$.
\item With principal stabiliser $\Gamma=\{(A,\zeta A):A\in T,\ \zeta^m=1\}$, $T$
the maximal torus, and facet groups $G(F^1_k)=\Delta\SU(2)_k$,
$G(F^0_k)=\{1\}\times U(1)_k$, one has $H_u=\Gamma\cdot\langle G(F):u\in F\rangle$,
and $Y_m\cong(K\times[0,1]^{m-1})/\!\sim$.
\end{enumerate}
\end{theorem}

\begin{proof}
(i) is proved as Theorem~\ref{thm:cube}, with the singular value decomposition in
place of Takagi's. (ii) If $(A,B)$ fixes $x(u)$, then at each cut $k=r_a$ ($a<\ell$) both $A$ and $B$
preserve $W_1\oplus\dots\oplus W_a$, so they are block diagonal. If $\dim W_a\ge2$, take
$k=r_{a-1}+1$. Then $T_k=e_{[r_{a-1}]}e_{[r_{a-1}]}^*\otimes q_a$ and
Lemma~\ref{lem:proj-stab-lr} gives $A_a\in\prod_\beta U(\beta)$, $B_a=z_aA_a$.
On a singleton level $A_a$ and $B_a$ act on a line and therefore differ by a phase.
This also covers a terminal singleton, for which there is no component $T_m$.
(iii) $U(\beta)$ is generated by its diagonal torus and the $\SU(2)$'s of
consecutive coordinates, and the phases are handled as in
Proposition~\ref{prop:facet-generated}.
\end{proof}

The principal stabiliser is now a torus times a finite group, so this
reconstruction is not of moment-angle type. For $m=2$, $Y_2=\PP^3$ with
$\SU(2)^2\to\SO(4)$, and this is the quadric picture for $n=3$: $u_1=0$ is
$\PP^1\times\PP^1$ and $u_1=1$ is $\PP^3_\R=\SO(3)$.

\paragraph{Complete skew forms.} Let $K=\SU(2m)$ act on skew-symmetric matrices
$S\in\Lambda^2\C^{2m}$ by $S\mapsto gSg^t$, and write $\omega_S$ for the
corresponding $2$-vector. The role of the compound matrices is now played by the
powers $\omega_S^k/k!\in\Lambda^{2k}\C^{2m}$, whose coordinates are the Pfaffians of
the principal $2k\times2k$ submatrices of $S$. The space of \emph{complete skew
forms} is
\[
S_m=\overline{\bigl\{([\omega_S],[\omega_S^2],\dots,[\omega_S^{m-1}]):
\operatorname{Pf}S\ne0\bigr\}}\subset\prod_{k=1}^{m-1}\PP\bigl(\Lambda^{2k}\C^{2m}\bigr),
\]
the wonderful compactification of $\PGL_{2m}(\C)/\mathrm{PSp}_{2m}(\C)$
\cite{DCP,Thaddeus,Massarenti}; its points are flags of even-dimensional subspaces
with nondegenerate $2$-forms on the successive quotients.
Let $f_i=e_{2i-1}\wedge e_{2i}$, $f_I=\bigwedge_{i\in I}f_i$, and for
$u\in[0,1]^{m-1}$ let $x(u)=([T_k(u)])_k$ with
$T_k(u)=\sum_{|I|=k}m_I(u)f_I$, the monomials $m_I$ being those of
Lemma~\ref{lem:monomials}. For $u\in(0,1]^{m-1}$ this is the point of
$\omega=\sum_id_if_i$, since $\omega^k/k!=\sum_{|I|=k}d_If_I$. Levels and blocks
are defined as before, but now consist of planes: the level $W_a$ is spanned by the
planes $f_t$, $r_{a-1}<t\le r_a$, and has dimension $2n_a$, and
$q_a=\sum_tc_tf_t$. The proof of Lemma~\ref{lem:support} applies verbatim and gives
\begin{equation}\label{eq:skew-support}
T_k(u)=f_{[r_a]}\wedge\frac{q_{a+1}^{\,k-r_a}}{(k-r_a)!}\qquad(r_a<k\le r_{a+1}),
\end{equation}
up to a positive scalar.

\begin{lemma}\label{lem:proj-stab-skew}
Let $q=c_1J\oplus\dots\oplus c_nJ$ with $c_t>0$. If $k\in U(2n)$ and
$kqk^t=\lambda q$, then $k=zQ$ with $z\in U(1)$ and $Q\in\prod_\beta\mathrm{Sp}(\beta)$,
the product of the compact symplectic groups of the blocks of equal $c_t$.
\end{lemma}
\begin{proof}
$kqq^*k^*=|\lambda|^2qq^*$, so $|\lambda|=1$ and $k$ preserves the eigenspaces of
$qq^*=\operatorname{diag}(c_t^2)\otimes I_2$. On a block, $k_\beta Jk_\beta^t=\lambda J$;
with $z^2=\lambda$, $Q_\beta=z^{-1}k_\beta$ is unitary and preserves $J$, so it lies
in $\mathrm{Sp}_{2|\beta|}(\C)\cap U(2|\beta|)=\mathrm{Sp}(|\beta|)$; the signs
$z_\beta=\pm z$ are absorbed, since $-I\in\mathrm{Sp}(|\beta|)$.
\end{proof}

\begin{theorem}[Complete skew forms]\label{thm:skew}
Let $m\ge2$ and $K=\SU(2m)$.
\begin{enumerate}[label=\textup{(\roman*)}]
\item $u\mapsto K\cdot x(u)$ is a homeomorphism $[0,1]^{m-1}\to S_m/K$. On the open
orbit the coordinates are the ratios $u_k=\sigma_{k+1}/\sigma_k$ of consecutive
spectral values in Youla's normal form.
\item The facet $u_k=0$ is the boundary divisor
$D_k=\{T_k\ \text{decomposable}\}$, and $u_k=1$ is a collision of adjacent
spectral values within a level. The vertex $(1,\dots,1)$ is the zero section
$M/\mu_m$, $M=\SU(2m)/\mathrm{Sp}(m)$, and $(0,\dots,0)$ is the closed orbit of
flags $V_2\subset V_4\subset\dots\subset V_{2m-2}$ of even-dimensional subspaces.
\item The stabiliser of $x(u)$ is
\[
H_u=\Bigl\{\operatorname{diag}(z_1Q_1,\dots,z_\ell Q_\ell)\in\SU(2m):
z_a\in U(1),\ Q_a\in\textstyle\prod_{\beta\subset W_a}\mathrm{Sp}(\beta)\Bigr\},
\]
of dimension $\ell-1+\sum_\beta|\beta|(2|\beta|+1)$.
\item With principal stabiliser $\Gamma=\mu_{2m}\cdot\mathrm{Sp}(1)^m$ and facet
groups $G(F^1_k)=\mathrm{Sp}(2)_k$, acting on the planes $k$ and $k+1$, and
$G(F^0_k)=U(1)_k=\{\operatorname{diag}(z^{m-k}I_{2k},z^{-k}I_{2m-2k})\}$, one has
$H_u=\Gamma\cdot\langle G(F):u\in F\rangle$, and
$S_m\cong(K\times[0,1]^{m-1})/\!\sim$.
\end{enumerate}
\end{theorem}

\begin{proof}
(i) The map is continuous by Lemma~\ref{lem:monomials}. Its image
$K\cdot x([0,1]^{m-1})$ is compact and contains the open orbit by Youla's normal
form, so it is all of $S_m$. For injectivity, suppose $g\,x(u)=x(u')$. A
decomposable $2k$-vector $\lambda$ is characterised by the fact that
$\{v:v\wedge\lambda=0\}$ has dimension $2k$. By \eqref{eq:skew-support} and the
injectivity of $v\mapsto v\wedge q^j$ for a nondegenerate $2$-form $q$ on
$\C^{2n}$ and $j<n$, $T_k(u)$ is decomposable exactly when $u_k=0$; this property
is $K$-invariant, so $L(u)=L(u')$. A singleton level has no internal ratios. On a level with at least two planes, let
$\eta_{a+1}=\overline{T_{r_a}}\lrcorner\,T_{r_a+1}$ be the contraction by the
Hermitian dual (with $T_0=1$). By \eqref{eq:skew-support}, $\eta_{a+1}$ is a
multiple of $q_{a+1}$, and contraction is equivariant under unitary maps, so
$g$ carries $q_{a+1}(u)$ to a multiple of $q_{a+1}(u')$. Youla's normal form shows
that the ratios $c_{t+1}/c_t$, which are the coordinates $u_t$ inside the level, are
determined by the orbit. Hence $u=u'$. A continuous bijection from a compact space
to a Hausdorff space is a homeomorphism.

(ii) As in Theorem~\ref{thm:cube}(ii): the points with a given zero set $L$ form
one $\SL_{2m}(\C)$-orbit, whose stabiliser is block upper triangular with diagonal
blocks $z_a\mathrm{Sp}_{2n_a}(\C)$. Its dimension is
$\sum_{a<b}4n_an_b+\sum_an_a(2n_a+1)+\ell-1=2m^2+m+\ell-1$, so the orbit has
codimension $\ell-1=|L|$ in $S_m$, of dimension $2m^2-m-1$. At $u=0$ every level is
a plane and $T_k=f_{[k]}$ for all $k$.

(iii) If $g$ fixes $x(u)$, then at each cut $k=r_a$ ($a<\ell$) the decomposable $T_k=f_{[r_a]}$ shows
that $g$ preserves $W_1\oplus\dots\oplus W_a$, so $g$ is block diagonal. If level $a+1$ contains at least two planes, take $k=r_a+1$.
Then \eqref{eq:skew-support} and the injectivity of
$\eta\mapsto f_{[r_a]}\wedge\eta$ on $2$-forms of the orthogonal complement give
$g_{a+1}\cdot q_{a+1}\in\C q_{a+1}$, and Lemma~\ref{lem:proj-stab-skew} gives
$g_{a+1}=z_{a+1}Q_{a+1}$. On a singleton level the block acts on a complex two-plane,
where $U(2)=U(1)\mathrm{Sp}(1)$ gives the same conclusion, including for the last level.
Conversely such $g$ multiplies $q^j$ by $z^{2j}$ and
every $T_k$ by a scalar.

(iv) $\mathrm{Sp}(\beta)$ is generated by the groups $\mathrm{Sp}(1)$ of its planes and
the groups $\mathrm{Sp}(2)$ of consecutive pairs of planes, which contain the root
groups of the long and short simple roots. The phases are handled as in
Proposition~\ref{prop:facet-generated}, now with the scalar $e^{2\pi i/2m}I\in\Gamma$.
\end{proof}

For $m=2$, $S_2=\PP(\Lambda^2\C^4)=\PP^5$ and $\operatorname{Pf}$ is the Klein
quadric: once more the quadric picture of Section~\ref{sec:akm}, now for $n=5$ with
$\SU(4)\to\SO(6)$. For $m=3$, Theorem~\ref{thm:skew} is the case
$\mathbb A=\mathbb H$ of Theorem~\ref{thm:cubic}: the stabilisers
$\mathrm{Sp}(1)^3$, $\mathrm{Sp}(2)\times\mathrm{Sp}(1)$ and $\mathrm{Sp}(3)$ are those of
its table.

\begin{remark}[All tube types]\label{rem:tube}
The irreducible Hermitian symmetric spaces of tube type are
$\mathrm{Sp}(m,\R)/U(m)$, $\SU(m,m)/S(U(m)\times U(m))$, $\SO^*(4m)/U(2m)$,
$\SO_0(2,n)/(\SO(2)\times\SO(n))$ ($n\ge3$) and $E_{7(-25)}/E_6U(1)$; in rank one there is
only the disc, which we exclude. The first three and the last are
the four families of Theorem~\ref{thm:tangent-simplex}, and for $\SO(2,n)$ the
holomorphic tangent space is $\C^n$ with its quadratic form, which is the quadric
picture of Section~\ref{sec:akm}. Theorems~\ref{thm:cube}, \ref{thm:collineations},
\ref{thm:skew} and~\ref{thm:cubic}, together with Theorem~\ref{thm:coh1}, therefore
give an orbit cube for every irreducible Hermitian symmetric space of tube type and
rank at least two:
the orbit space of the compact group on the wonderful
compactification is $[0,1]^{r-1}$, $r$ the rank, with ratios of consecutive spectral values as coordinates. The classical stabilisers are built from levels
and blocks of orthogonal, unitary or symplectic type; the exceptional stabiliser
Lie algebras are described in Theorem~\ref{thm:cubic}.
\end{remark}

\section{The cubic series}\label{sec:cubic}

Let $\mathbb A\in\{\R,\C,\mathbb H,\mathbb O\}$, $d=\dim_\R\mathbb A$, and
$J=J_3(\mathbb A)\otimes\C$, of dimension $3d+3$:
\[
\begin{array}{c|cccc}
 \mathbb A&\R&\C&\mathbb H&\mathbb O\\\hline
 J&\Sym^2\C^3&M_3(\C)&\Lambda^2\C^6&J_\C\\
 N&\det&\det&\operatorname{Pf}&N\\
 K&\SU(3)&\SU(3)\times\SU(3)&\SU(6)&E_6\\
 H_{\mathbb A}&\SO(3)&\Delta\SU(3)&\mathrm{Sp}(3)&F_4\\
 \Sigma&\text{Veronese }\PP^2&\PP^2\times\PP^2&G(2,6)&E_6/\mathrm{Spin}(10)U(1)
\end{array}
\]
Here $\Sigma\subset\PP(J)$, the locus of rank one, is a Severi variety of dimension
$2d$, and $\PP(J)\setminus\{N=0\}\cong T(M/\mu_3)$, $M=K/H_{\mathbb A}$, by
Theorem~\ref{thm:tangent-simplex}. We use the following standard facts, most of
which were recalled in Section~\ref{sec:background} \cite{McC,FK,Roos,SV}.
\begin{enumerate}[label=(J\arabic*),nosep]
\item\label{J:adjoint} The \emph{adjoint} $x^\#$ is the quadratic map defined by
$T(x^\#,y)=dN_x(y)$, $T$ the trace form. It satisfies $(x^\#)^\#=N(x)\,x$, and
$x^\#=0$ exactly when $x$ has rank at most one. For symmetric and general matrices it is the adjugate. For the skew model,
fix the Jordan-algebra identification $J\cong\Lambda^2\C^6$ and a volume form
$\mathrm{vol}$ such that $N(x)\mathrm{vol}=x^3/3!$. Then
$dN_x(y)\mathrm{vol}=(x^2/2)\wedge y$. Thus $x^2/2\in\Lambda^4\C^6$
represents $dN_x\in J^*$ under the wedge pairing; the trace form
$T:J\to J^*$ identifies this covector with $x^\#\in J$.
All formulas in $J$ use this identification, whereas the complete-skew-form
model retains the separate factors $\Lambda^2\C^6$ and $\Lambda^4\C^6$.
\item\label{J:frame} For a Jordan frame $e_1,e_2,e_3$ and $D=\sum s_ie_i$,
$D^\#=s_2s_3\,e_1+s_1s_3\,e_2+s_1s_2\,e_3$ and $N(D)=s_1s_2s_3$.
\item\label{J:spectral} Every $x\in J$ is $\alpha\,k(s_1e_1+s_2e_2+s_3e_3)$ with
$k\in K$, $|\alpha|=1$ and unique spectral values $s_1\ge s_2\ge s_3\ge0$, which are
continuous and $K$-invariant; $x$ has rank one exactly when $s_2=s_3=0$.
\item\label{J:equiv} Let $\tau$ be the conjugation of $J$ fixing $J_3(\mathbb A)$. It
normalises $K$, and $(kx)^\#=\tau k\tau\,(x^\#)$ for $k\in K$: indeed $N(kx)=N(x)$
gives $(kx)^\#=(k^{-1})^Tx^\#$, transpose for $T$, and $(k^{-1})^T=\tau k\tau$
because $k$ is unitary for $T(x,\tau y)$.
\item\label{J:peirce} The Peirce decomposition \cite{Jacobson,FK} for $e_1$ is
$J=\C e_1\oplus J_{1/2}(e_1)\oplus J_0(e_1)$, with $\dim J_{1/2}(e_1)=2d$ and $J_0(e_1)$ the
spin factor of dimension $d+2$, with identity $e_2+e_3$ and nondegenerate quadratic
norm $q$. The cone over $\Sigma$ has tangent space $\C e_1\oplus J_{1/2}(e_1)$ at $e_1$.
\end{enumerate}

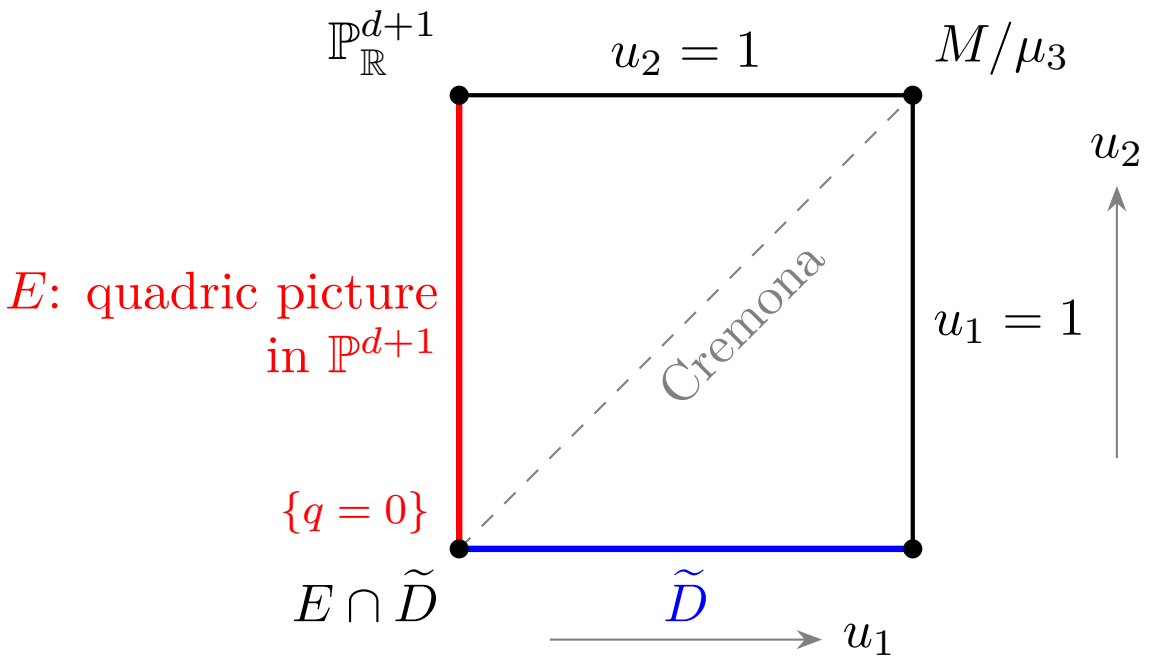
\begin{figure}[t]\centering
\begin{tikzpicture}[scale=3.0,>=Stealth]
\draw[thick] (1,0)--(1,1)--(0,1);
\draw[very thick,red] (0,0)--(0,1);
\draw[very thick,blue] (0,0)--(1,0);
\draw[dashed,gray] (0,0)--(1,1);
\foreach \p in {(0,0),(1,0),(0,1),(1,1)} \fill \p circle (0.6pt);
\node[left,red,align=right,font=\small] at (0,0.5) {$E$: quadric picture\\ in $\PP^{d+1}$};
\node[below,blue,font=\small] at (0.5,0) {$\widetilde D$};
\node[right,font=\small] at (1,0.5) {$u_1=1$};
\node[above,font=\small] at (0.5,1) {$u_2=1$};
\node[below left,font=\small] at (0,0) {$E\cap\widetilde D$};
\node[above right,font=\small] at (1,1) {$M/\mu_3$};
\node[above left,font=\small] at (0,1) {$\PP^{d+1}_\R$};
\node[left,font=\scriptsize,red] at (-0.02,0.08) {$\{q=0\}$};
\node[gray,font=\small,rotate=45] at (0.62,0.5) {Cremona};
\draw[->,gray] (0.2,-0.2)--(0.8,-0.2) node[right,font=\small,black] {$u_1$};
\draw[->,gray] (1.45,0.2)--(1.45,0.8) node[above,font=\small,black] {$u_2$};
\end{tikzpicture}
\caption{The orbit square of the cubic series. The red side is $E/K$. The isotropy group acts on the fibre $\PP^{d+1}$ exactly as
$\SO(d+2)$ acts on $\PP^{d+1}_\C$ in Theorem~\ref{thm:coh1}: from the quadric
$\{q=0\}$ at $(0,0)$ to the real points at $(0,1)$. The blue side is $\widetilde D/K$. The Cremona involution reflects the square in the dashed
diagonal and exchanges $E$ and $\widetilde D$; the vertex $(1,1)$ represents the zero section
of the tangent-bundle model of the projective complement.}\label{fig:square}
\end{figure}

Let
\[
Y=\overline{\bigl\{([x],[x^\#]):N(x)\ne0\bigr\}}\subset\PP(J)\times\PP(J),\qquad
k\cdot([y_1],[y_2])=([ky_1],[\tau k\tau\,y_2]),
\]
which is $K$-invariant by \ref{J:equiv}. The quadrics $x\mapsto x^\#$ generate the
ideal of $\Sigma$, and $Y$ is the graph of the corresponding Cremona
transformation; the first projection identifies it with $\mathrm{Bl}_\Sigma\PP(J)$
\cite{ESB,Zak}. For $\mathbb A=\R,\C,\mathbb H$, $Y$ is $X_3$, $Y_3$, respectively $S_3$, and in all four cases its open orbit is the projective homogeneous space
\[
Y^\circ=\PP(J)\setminus\{N=0\}
 \cong K_\C/\widehat H_{\mathbb A,\C}
 \cong \bigl(K_\C/(H_{\mathbb A})_\C\bigr)/\mu_3,
\]
where $\widehat H_{\mathbb A,\C}=\{g\in K_\C:ge\in\C^*e\}$ and
$\widehat H_{\mathbb A,\C}/(H_{\mathbb A})_\C\cong\mu_3$.
The affine homogeneous space $K_\C/(H_{\mathbb A})_\C$ is the Milnor fibre
$\{N=1\}$. The variety $Y$ is the wonderful compactification of this projective homogeneous space
\cite{DCP}. For $y\in Y$ put $\varphi_i(y)=s_2(y_i)/s_1(y_i)$, and for
$u\in[0,1]^2$
\[
x(u)=\bigl([e_1+u_1e_2+u_1u_2e_3],\ [u_1u_2\,e_1+u_2\,e_2+e_3]\bigr).
\]
By \ref{J:frame}, for $u_1u_2>0$ this is $([D],[D^\#])$ with $D=e_1+u_1e_2+u_1u_2e_3$.
Figure~\ref{fig:square} summarises the result.

\begin{theorem}[The cubic series]\label{thm:cubic}
Let $\mathbb A$, $d$ and $Y$ be as above.
\begin{enumerate}[label=\textup{(\roman*)}]
\item $\varphi=(\varphi_1,\varphi_2)$ identifies $Y/K$ with $[0,1]^2$, with inverse
$u\mapsto K\cdot x(u)$.
\item The side $u_1=0$ is $E/K$ for the exceptional divisor $E$, and $u_2=0$ is $\widetilde D/K$ for the strict
transform $\widetilde D$ of $D=\{N=0\}$; $u_1=1$ and $u_2=1$ are the walls
which, on the open orbit, are $s_1=s_2$ and $s_2=s_3$. The vertex $(1,1)$ represents $M/\mu_3$ and $(0,0)$ represents the closed
orbit $E\cap\widetilde D$.
\item \emph{Cremona symmetry.} $\iota(y_1,y_2)=(y_2,y_1)$ preserves $Y$, satisfies
$\iota(k\cdot y)=(\tau k\tau)\cdot\iota(y)$, induces $(u_1,u_2)\mapsto(u_2,u_1)$,
and exchanges $E$ and $\widetilde D$.
\item \emph{The exceptional side is the quadric picture.} The fibre of $E$ over
$[e_1]$ is $\PP(J_0(e_1))\cong\PP^{d+1}$, and $K_{[e_1]}$ acts on it through
$\SO(d+2)$ and scalars, preserving $\{q=0\}$. This is the action of
Theorem~\ref{thm:coh1} with $n=d+1$; its orbit interval is the side $u_1=0$, with
the quadric at $(0,0)$ and $\PP^{d+1}_\R$ at $(0,1)$, the real points for the compact
real form of $J_0(e_1)$ described in the proof.
\item The stabiliser Lie algebras are given below. Put
\[
\begin{array}{c|cccc}
\mathbb A&\R&\C&\mathbb H&\mathbb O\\\hline
\mathfrak l_{\mathbb A}&0&\mathfrak t^2&\mathfrak{sp}(1)^3&\mathfrak{so}(8)\\
\mathfrak w_{\mathbb A}&\mathfrak{so}(2)&\mathfrak u(2)&
\mathfrak{sp}(2)\oplus\mathfrak{sp}(1)&\mathfrak{so}(9)
\end{array}
\]
and $\mathfrak h_{\mathbb A}=\operatorname{Lie}(H_{\mathbb A})$.
For $d=1,2,4,8$ let $h=\dim\mathfrak l_{\mathbb A}=0,2,9,28$.
Every side in the table means its relative interior:
\[
\begin{array}{c|c|c}
 \text{face}&\operatorname{Lie}(K_{x(u)})&\dim\\\hline
 (0,1)^2&\mathfrak l_{\mathbb A}&h\\
 u_1=1\text{ or }u_2=1&\mathfrak w_{\mathbb A}&h+d\\
 u_1=0\text{ or }u_2=0&\mathfrak l_{\mathbb A}\oplus\mathfrak u(1)&h+1\\
 (0,1),\ (1,0)&\mathfrak w_{\mathbb A}\oplus\mathfrak u(1)&h+d+1\\
 (0,0)&\mathfrak l_{\mathbb A}\oplus\mathfrak t^2&h+2\\
 (1,1)&\mathfrak h_{\mathbb A}&h+3d
\end{array}
\]
This table determines the identity components up to finite central quotients;
it does not discard those quotients or the other components when forming
$K/K_{x(u)}$. The full classical stabilisers are given in
Theorems~\ref{thm:cube}, \ref{thm:collineations} and~\ref{thm:skew}.
\end{enumerate}
\end{theorem}

\begin{proof}
(i) By \ref{J:spectral} and \ref{J:equiv}, $\varphi$ is continuous and
$K$-invariant. The spectral values of the components of $x(u)$ are
$(1,u_1,u_1u_2)$ and $(1,u_2,u_1u_2)$, so $\varphi(x(u))=u$. If $N(x)\ne0$, then
$[x]=k[D]$ with $u_1=s_2/s_1$, $u_2=s_3/s_2$, and $[x^\#]=\tau k\tau[D^\#]$; so the
graph, and hence $Y$, lies in the compact set $K\cdot x([0,1]^2)$. As
$\varphi\circ x=\mathrm{id}$, each orbit meets the section once.

(iii) $(x^\#)^\#=N(x)x$, so $\iota$ preserves the graph and $Y$; equivariance
follows from \ref{J:equiv}.

(ii) $E=\{[y_1]\in\Sigma\}=\{u_1=0\}$ by \ref{J:spectral}. A graph point with
$N(x)=0$, $x\notin\Sigma$ has spectral values $(s_1,s_2,0)$, $s_2>0$, so $x^\#$ has
spectral values $(s_1s_2,0,0)$ and lies in $\{u_2=0\}$; thus
$\widetilde D\subset\iota(E)$, and both are irreducible divisors, so they coincide.
At $u=(1,1)$, $x(u)=([e],[e])$, whose orbit is $M/\mu_3$. The corner $(0,0)$ is a
single $K$-orbit in $E\cap\widetilde D$, which is $K_\C$-invariant, hence a closed
$K_\C$-orbit.

(iv) By \ref{J:peirce} and unitarity of $K_{[e_1]}$ for $T(x,\tau y)$, the normal
space to $\Sigma$ at $[e_1]$ is represented equivariantly, up to a character, by
$J_0(e_1)$. The points of $Y$ over $[e_1]$ are the limits of
$([e_1+tw],[(e_1+tw)^\#])$, $w\in J_0(e_1)$, and
$(e_1+tw)^\#=t\hat w+t^2w^\#$, where $\hat w$ is the conjugation of the spin factor
($\widehat{ae_2+be_3}=be_2+ae_3$), an isometry of $q$. So $x(0,u_2)$ corresponds to
$w=e_2+u_2e_3$. The isotropy group of $[e_1]$ is $S(U(1)\times U(2))$,
$S(U(1)\times U(2))^2$, $S(U(2)\times U(4))$ or $\mathrm{Spin}(10)U(1)$, acting on
$J_0(e_1)=\Sym^2\C^2,\ M_2(\C),\ \Lambda^2\C^4,\ \C^{10}$ through
$\SU(2)\to\SO(3)$, $\SU(2)^2\to\SO(4)$, $\SU(4)\to\SO(6)$, $\mathrm{Spin}(10)\to\SO(10)$
and scalars. Write a real $2\times2$ block as
$w=tI+v$ with $v$ trace free, so that $q(w)=t^2-|v|^2$, and let $V_0$ be the space of real
trace-free blocks. The compact real form is $\R I\oplus iV_0$, on which $q$ is positive
definite; its projectivisation is the $\PP^{d+1}_\R$ of Figure~\ref{fig:square}. It contains
$e_2+e_3$ and misses $e_2$. In an orthonormal basis of this compact form, the invariant $t$
of Theorem~\ref{thm:coh1}, normalised, is $2u_2/(1+u_2^2)$ on $w$, increasing in $u_2$.
For a normal direction with $q(w)=0$ the path $e_1+tw$ lies in the cubic, and the
corresponding limits are obtained by approximating $w$ by directions with $q(w)\ne0$.

(v) For $u_1u_2>0$, $k[D]=[D]$ gives $kD=\lambda D$ with $\lambda^3=1$, realised by
the centre; so the stabiliser is $\mu_3$ times that of $D$. Write $D=c\,p\cdot e$,
$c>0$, with $p=\exp(iX)$ the positive Peirce scaling; $X$ lies in $\mathfrak m$, and
by Mostow's decomposition the stabiliser of $D$ in $K$ is the centraliser of $X$
in $H_{\mathbb A}$. Its identity component is
$1,T^2,\mathrm{Sp}(1)^3,\mathrm{Spin}(8)$ for distinct values,
$\SO(2),U(2),\mathrm{Sp}(2)\times\mathrm{Sp}(1),\mathrm{Spin}(9)$ for exactly two equal
values, and $H_{\mathbb A}$ at $D=e$ \cite{Yokota,Harvey}. In the exceptional case
three distinct spectral values determine the ordered Jordan frame; two equal
values determine the primitive idempotent for the simple value. Their stabilisers
in $F_4$ are $\mathrm{Spin}(8)$ and $\mathrm{Spin}(9)$, respectively
\cite[Thms.~2.7.1 and~2.7.4]{Yokota}.
For example, for $\mathbb A=\R$ and distinct values the full centraliser
is $(\mathbb Z/2)^2$, and the full projective stabiliser is
$\mu_3\cdot(\mathbb Z/2)^2$.

For the three classical families the boundary Lie algebras follow directly
from the full stabilisers of Section~\ref{sec:cube}. For $\mathbb A=\mathbb O$,
$\operatorname{Lie}(K_{[e_1]})=\mathfrak{so}(10)\oplus\mathfrak u(1)$;
the central summand acts by scalars on the normal space and hence trivially
on its projectivisation. The stabiliser Lie algebras for the
$\SO(10)$-action on $\PP^9$ are $\mathfrak{so}(8)$ at a principal orbit,
$\mathfrak{so}(9)$ at the real orbit, and
$\mathfrak{so}(2)\oplus\mathfrak{so}(8)$ at the quadric.
Taking their preimages adds the central $\mathfrak u(1)$ and proves the
remaining rows. Moreover $\dim K_{[e_1]}=\dim K-4d$ and the
fibre orbits have dimensions $2d+1$, $d+1$, $2d$, respectively.
The side $u_2=0$ follows from (iii). Note that $\dim K-h=6d+2=\dim_\R Y-2$.
\end{proof}

\begin{remark}
The identity components of the principal stabilisers are the connected
triality groups of the composition algebras. A triality triple of norm-preserving linear maps satisfies
$g_1(x)g_2(y)=g_3(xy)$. For $\R$ this leaves the four sign triples
$(\epsilon_1,\epsilon_2,\epsilon_1\epsilon_2)$, forming $(\mathbb Z/2)^2$.
The increase by $d$ in stabiliser dimension at a collision reflects the
rank-two Jordan algebra and fits the pattern of the Freudenthal magic square. This is the $4\times4$ array of Lie algebras that Freudenthal and Tits
attach to pairs of the algebras $\R,\C,\mathbb H,\mathbb O$ \cite{BS,Baez}. Its first
row $\mathfrak{so}(3),\mathfrak{su}(3),\mathfrak{sp}(3),\mathfrak f_4$ gives our
groups $H_{\mathbb A}$, and its second row
$\mathfrak{su}(3),\mathfrak{su}(3)^2,\mathfrak{su}(6),\mathfrak e_6$ gives our
groups $K$. For $\mathbb A=\R$ the exceptional side is the orbit interval of $\SO(3)$ on
$\PP^2_\C$ with which this article began.
\end{remark}

\section{The real structure}\label{sec:real}

A \emph{real structure} on a complex manifold is an antiholomorphic involution;
its fixed points are the \emph{real points}. Complex conjugation of $\PP^n_\C$ is the
standard example, with real points $\PP^n_\R$, and on
$T\PP^n_\R=\PP^n_\C\setminus Q$ it is the fibrewise antipodal map
(Section~\ref{sec:akm}). In higher rank, conjugation alone is only
twisted-equivariant: it intertwines the action of $k$ with that of $\tau k\tau\ne
k$. Composing it with the Cremona map, or with inversion of matrices, restores
equivariance.

Let $Z$ be $X_m$, $Y_m$, $S_m$ or the cubic compactification $Y$ of
Theorem~\ref{thm:cubic}, with its compact group $K$. Write
$Z^\circ\cong TN_0$, where $N_0=M/\mu$ is the compact zero section and
$\mu$ is the cyclic group of order $\deg f$ generated by the monodromy. On the open orbit define
\[
\begin{array}{ll}
\sigma[S]=[\overline S^{-1}]& (X_m\text{ and }S_m),\\
\sigma[A]=[(A^*)^{-1}]& (Y_m),\\
\sigma[x]=[\tau(x^\#)]& (Y).
\end{array}
\]
For $E=\C^a$ with its standard oriented real orthonormal basis, let
$\star:\Lambda^bE\to\Lambda^{a-b}E$ be the complex-linear extension of
real Hodge duality. Thus
\[
\star\Lambda^b(g)=\det(g)\Lambda^{a-b}(g^{-t})\star,
\qquad \star^2=(-1)^{b(a-b)}.
\]
In particular $\star\circ\mathrm{conj}$ intertwines the exterior-power
representations of $\SU(a)$.

\begin{proposition}[The real structure]\label{prop:real}
\begin{enumerate}[label=\textup{(\roman*)}]
\item $\sigma$ extends to a $K$-equivariant antiholomorphic involution of $Z$.
For $X_m$ and $Y_m$ its $k$-th compound component is
$[\star\overline{T_{m-k}}\star^{-1}]$; for $S_m$ its $k$-th exterior-power
component is $[\star\overline{T_{m-k}}]$; and on $Y$ it is
$(y_1,y_2)\mapsto(\tau y_2,\tau y_1)$.
\item On $Z^\circ\cong TN_0$, $\sigma$ is the fibrewise antipodal map.
\item On the orbit cube it reverses the coordinates:
$(u_1,\ldots,u_{r-1})\mapsto(u_{r-1},\ldots,u_1)$.
Its fixed point set in $Z$ is exactly $N_0$.
\item $Z/\sigma$ is a topological manifold if and only if $\dim_\R N_0=2$.
This occurs only for $Z=X_2=\PP^2_\C$, where $Z/\sigma\cong S^4$.
\end{enumerate}
\end{proposition}

\begin{proof}
(i) For symmetric or skew matrices, unitarity gives
$\overline{gSg^t}^{-1}=g\overline S^{-1}g^t$.
For general matrices,
$((A M B^{-1})^*)^{-1}=A(M^*)^{-1}B^{-1}$ for unitary $A,B$.
The Hodge identity shows that on the open orbit the compound formula in (i)
agrees projectively with conjugate inversion (with inverse transpose in the
general case). It defines an antiholomorphic involution of the ambient product:
the signs from $\star^2$ disappear on projectivisation. Since it preserves the
open graph, it preserves its closure.

For skew forms, write $f_i=e_{2i-1}\wedge e_{2i}$ and
$\omega=\sum_i d_i f_i$ with $d_i>0$. Then
\[
\star\frac{\omega^{m-k}}{(m-k)!}
 =\Bigl(\prod_i d_i\Bigr)
   \frac{(\sum_i d_i^{-1}f_i)^k}{k!}.
\]
The skew matrix $\overline S^{-1}$ corresponds to
$-\sum_i d_i^{-1}f_i$, so this identity gives the asserted projective formula
on the diagonal section. The maps $\star\circ\mathrm{conj}$ are
$\SU(2m)$-equivariant, and Youla's normal form gives the formula on the whole
open orbit. Again it extends to the closure and squares to the identity.
For $Y$, the identity $(x^\#)^\#=N(x)x$ and (J4) show directly that the
swap composed with $\tau$ preserves the graph and commutes with $K$.

(ii) For $X_m$, write $S=Ue^HU^t$ with $H$ real symmetric and traceless.
Then $\overline S^{-1}=Ue^{-H}U^t$, the map $[U,H]\mapsto[U,-H]$.
For $Y_m$, polar decomposition $A=Ue^H$ gives
$(A^*)^{-1}=Ue^{-H}$.

For $S_m$, put $J_0=J\oplus\cdots\oplus J$ and use the lift
$S\mapsto-\overline S^{-1}$ on $F=\{\operatorname{Pf}S=1\}$.
It preserves $F$ and fixes $J_0$. On a positive diagonal representative
$S=\operatorname{diag}(e^{t_1}J,\ldots,e^{t_m}J)$, $\sum_i t_i=0$,
it sends every $t_i$ to $-t_i$. These representatives are the images of a
Cartan subspace in Mostow coordinates for $\SU(2m)/\mathrm{Sp}(m)$:
$\exp(iX)$ acts by congruence with blocks $e^{t_i/2}I_2$.
Every tangent vector is conjugate under $\mathrm{Sp}(m)$ to such a vector,
so equivariance identifies the lift with $[k,X]\mapsto[k,-X]$ everywhere.

For $Y$, every point of $F$ is $kpe$, with $p=\exp(iX)$ a positive Peirce
scaling of determinant one and $X$ in a Cartan subspace. By (J2) and (J4),
$\tau((kpe)^\#)=kp^{-1}e$. Thus the same Mostow-coordinate formula holds.
The lifts just described commute with scalar monodromy (in the cubic case
$\overline\zeta^{\,2}=\zeta$ for $\zeta^3=1$).
They therefore descend to fibrewise antipodes on $T(M/\mu)$.

(iii) Choose $w\in K$ reversing the diagonal frame: a signed real permutation
matrix for $X_m$, the pair of such matrices for $Y_m$, a permutation of the
symplectic planes in $\mathrm{Sp}(m)$ for $S_m$, and an element of
$H_{\mathbb A}$ exchanging $e_1,e_3$ for $Y$.
Conjugate inversion on the positive section reverses the consecutive ratios
after their order is restored. Hence
$\sigma(x(u))=w x(u^{\mathrm{rev}})$ on the open orbit and, by continuity,
on the whole cube. Equivariance gives
$\sigma(gx(u))=gw x(u^{\mathrm{rev}})$.
If this equals $gx(u)$, uniqueness of the section gives
$u=u^{\mathrm{rev}}$ and $wx(u)=x(u)$.
The first component has nonnegative ordered coefficients
$(1,d_2,\ldots,d_r)$; reversing them can give a proportional vector only
when they are all equal. Thus every $u_i=1$.
Conversely the orbit at $(1,\ldots,1)$ is fixed by (ii).

(iv) Outside $N_0$ the involution is free. Near a point of $N_0$, part (ii) gives
the quotient model
\[
\R^n\times(\R^n/\{\pm1\})
 =\R^n\times\operatorname{Cone}(\R\PP^{n-1}),\qquad n=\dim_\R N_0.
\]
For $n\ge3$ its local integral homology in degree $n+2$ contains
$H_1(\R\PP^{n-1};\mathbb Z)=\mathbb Z/2$, so it cannot be a
$2n$-manifold. In our families $n\ge2$, with equality only for
$M=\SU(2)/\SO(2)=S^2$, $N_0=\R\PP^2$, $Z=X_2=\PP^2_\C$.
In that case $\sigma[S]=[J\overline S J^t]$.
On $\Sym^2\C^2$ this antilinear map squares to the identity, so a basis of
its real fixed subspace identifies its projectivisation with ordinary
complex conjugation. The quotient is the Arnold--Kuiper--Massey sphere.
\end{proof}

Thus the two roles of conjugation in \cite{LSV} separate in higher rank. As a real
structure, $\sigma$ is the fibrewise antipode of the projective-complement model on every
compactification above, but its quotient is singular along the zero section once
$\dim N_0\ge3$. The higher spheres come from a different mechanism: the
zero-section stabiliser $H_{\mathbb A}$ acts with cohomogeneity one on the Severi
variety $\Sigma$, the complexification of $\PP^2(\mathbb A)$, and Atiyah and Berndt
\cite[Thm.~B]{AB} use this action to map $\Sigma$ onto $S^{3d+1}$, with fibres
$S^{d-1}$ away from two exceptional loci: the real plane $\PP^2(\mathbb A)$, and the
hypersurface at infinity, which has no real points and is mapped onto the antipodal
copy of $\PP^2(\mathbb A)$. For $d=1$ this is again
$\PP^2_\C/\mathrm{conj}=S^4$, now with $\PP^2_\C$ the Veronese surface: the blow-up
centre of $X_3$.

\section{Further directions}\label{sec:conj}
\paragraph{Transverse Milnor fibres.} Along the rank-$k$ stratum of a symmetric
determinant, $k\le m-2$, the Schur complement identifies the transverse singularity with
the determinant of size $m-k$ (for $k=m-1$ the hypersurface is smooth). Its Milnor fibre is therefore again a tangent
bundle, with the monodromy described above. A natural next step is to determine
how these models fit together along each stratum, including the monodromy of
the resulting local systems. The boundary of the orbit cube records precisely
the successive losses of rank that such a description must accommodate.

\paragraph{The two conjugations.} The real structure $\sigma$ fixes only the
compact zero section, and its quotient has local model
$\R^n\times\operatorname{Cone}(\R\PP^{n-1})$ there. The conjugation $\tau$
of the Jordan algebra has different fixed points and is only
twisted-equivariant. Comparing these two quotients with the maps of
Atiyah--Berndt on the Severi varieties may clarify how their sphere
constructions interact with the exceptional divisor. Any extension must
account for both the quadric fibration over the Severi variety and the
Cremona symmetry exchanging the two boundary divisors.

\medskip
We close with a photograph from the conference held in Cuernavaca in January 2007 to
celebrate L\^e's sixtieth birthday.

\begin{figure}[H]\centering
\includegraphics[width=\textwidth]{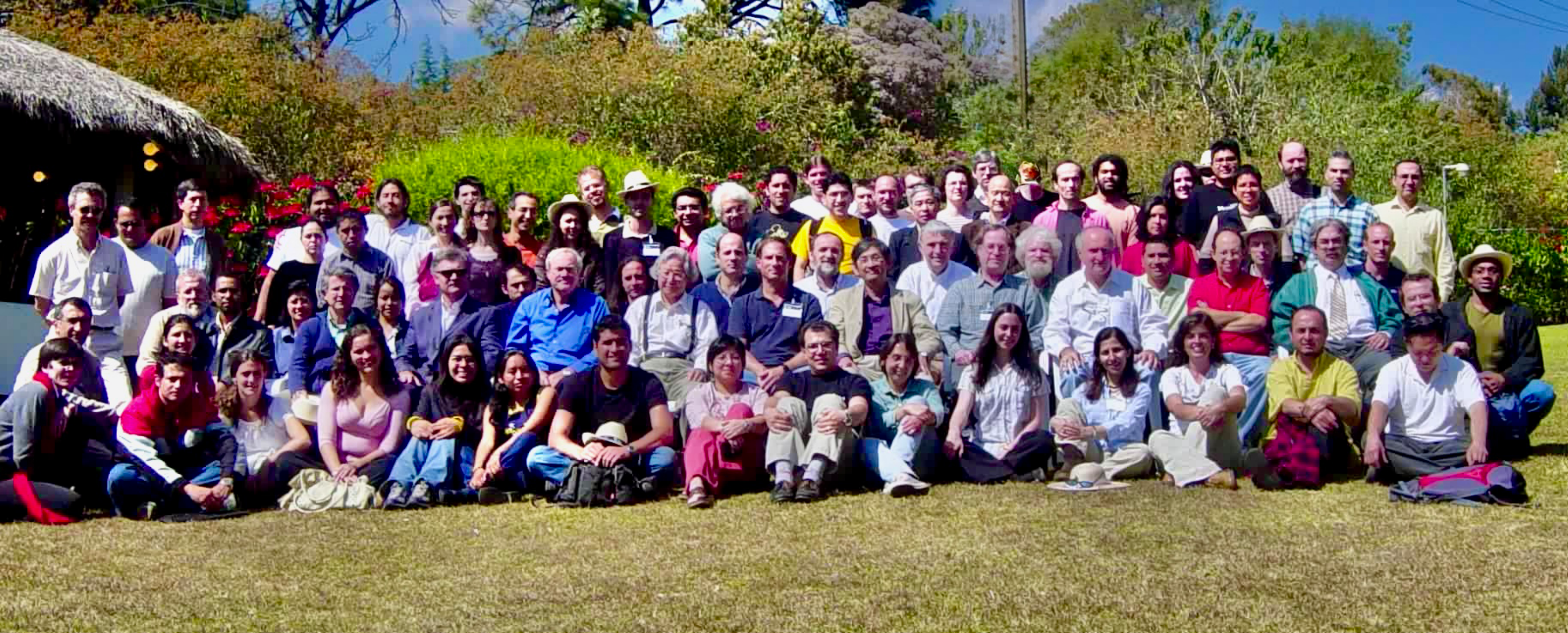}
\caption*{L\^e-fest: celebrating L\^e D\~ung Tr\'ang's sixtieth birthday in Cuernavaca,
 Mexico, January 2007. He is in the middle of the second row, wearing a light brown jacket.}
\end{figure}

\section*{Statements and declarations}
\textbf{Funding.} J.~Seade was partially supported by UNAM--PAPIIT IN101424.
  A.~Verjovsky was partially supported by UNAM--PAPIIT IN103324.

\textbf{Competing interests.} The authors have no competing interests to declare.

\textbf{Data availability.} Not applicable: no data were generated or analysed in this work.

\textbf{Use of AI.} Parts of the computations, the checking of stabiliser tables and the drafting of
this text were carried out with the assistance of AI systems (Claude, Anthropic, and ChatGPT, OpenAI).
The authors are responsible for all statements and proofs.

\end{document}